\pdfoutput=1
\documentclass[11pt]{article}
\usepackage[margin=1in]{geometry}
\usepackage{microtype}
\usepackage{amsmath,amssymb,amsthm,amsfonts,mathtools}
\usepackage{graphicx,booktabs,tikz}
\usetikzlibrary{arrows.meta,decorations.markings,calc}
\usepackage{algorithm,algorithmic}
\usepackage[colorlinks=true,linkcolor=blue!50!black,citecolor=blue!50!black]{hyperref}

\theoremstyle{plain}
\newtheorem{theorem}{Theorem}[section]
\newtheorem{lemma}[theorem]{Lemma}
\newtheorem{proposition}[theorem]{Proposition}
\newtheorem{corollary}[theorem]{Corollary}
\theoremstyle{definition}

\newtheorem{assumption}[theorem]{Assumption}
\theoremstyle{remark}

\newcommand{\R}{\mathbb{R}}
\newcommand{\Z}{\mathbb{Z}}
\newcommand{\HH}{\mathbb{H}^2}
\newcommand{\EE}{\mathbb{E}^2}
\newcommand{\sphere}{\mathbb{S}^2}
\newcommand{\dA}{\,dA}
\newcommand{\osc}{\operatorname{osc}}
\newcommand{\norm}[1]{\lVert #1 \rVert}
\newcommand{\abs}[1]{\lvert #1 \rvert}
\newcommand{\tri}{\triangle}
\newcommand{\range}{\operatorname{range}}
\newcommand{\rank}{\operatorname{rank}}
\newcommand{\ip}[2]{\langle #1,#2\rangle}
\newcommand{\Ga}{\Gamma}
\usepackage{xcolor}

\title{Conformal Bernstein--B\'ezier Splines on Compact Two-Manifolds of
Positive Genus: Construction, Algorithm, and Experiments}
\author{Shelvean Kapita\\[2pt]
\small Department of Mathematics, Texas A\&M University, College Station, TX 77843, USA\\
\small \texttt{kapita@tamu.edu}}
\date{}

\begin{document}
\maketitle

\begin{abstract}
Every smooth closed two-dimensional Riemannian manifold is isometric to a
quotient of one of the three constant-curvature model surfaces by a group
of isometries, carrying a conformal metric: the round sphere in genus zero, the flat plane
in genus one, and the hyperbolic plane in every higher genus, with the
nonorientable surfaces arising from quotients by groups containing
orientation-reversing isometries. This paper treats the genus one and
higher cases with smooth splines in broken Bernstein--B\'ezier form,
continuing the genus-zero construction. Everything is two-dimensional: the
surfaces are compact two-manifolds, closed or with a boundary of closed
model geodesics, orientable or not, the model surfaces
are two-dimensional, and the discretization is by bivariate splines on a
planar or hyperbolic polygon.\par
Topology
enters through the identification of the sides of a fundamental polygon,
which appears in the computation only as additional rows of the smoothness
matrix; geometry enters through the conformal factor, a single positive
function on the polygon that multiplies the load vector, the mean-value
constraint and the mass matrix. The stiffness matrix is the flat Dirichlet
matrix of the polygon for every surface.\par
The construction is carried out for
the torus, the Klein bottle, the M\"obius strip and the Bolza surface, with
the Gauss--Bonnet theorem used at every level as the check on the
identifications, and the Poisson equation and the Laplace--Beltrami
eigenvalue problem are solved on them. The experiments reproduce the closed-form
spectra of the flat quotients, the rates $d+1$ in $L^2$ and $d$ in energy
for the Poisson problem on a conformal torus and a conformal Klein bottle,
the rate $2d$ for the eigenvalues of a conformal M\"obius band against a
Fourier reference and of the Bolza surface against published values, and
measurements of the conditioning and sparsity of the constrained systems.
\end{abstract}


\section{Introduction}\label{sec:intro}

Throughout this paper a surface means a smooth compact two-dimensional
Riemannian manifold, closed or with a boundary of the kind admitted in
Section~\ref{ssec:weak}, with or without an embedding in $\R^3$ and
orientable or not, and every construction is two-dimensional: the domains are planar
or hyperbolic polygons, the splines are bivariate, and the differential
operator is the Laplace--Beltrami operator of a two-dimensional metric.
That operator is the model problem for second-order elliptic computation on
surfaces, and arises in geometry processing, in the modeling of diffusion
on interfaces and membranes, and in spectral shape analysis
\cite{DziukElliott13, BonitoDemlowNochetto20, ReuterWP06}. The genus-zero paper \cite{Kap26genus0} discretizes it by writing the surface as the unit sphere with
a conformal metric $e^{2\lambda} g_{\sphere}$, so that the whole geometry is
one scalar function $\lambda$ on the sphere. Two identities carry the
computation: the area element of the conformal metric is $e^{2\lambda}$
times the round one, and the Dirichlet energy is the round energy. The
stiffness matrix is therefore the round-sphere matrix for every surface and
the surface enters only through $w = e^{2\lambda}$ at the quadrature points
of the load vector, the mean-value constraint and the weighted mass matrix.

This paper continues the construction to every other closed surface. By the
uniformization theorem \cite[Ch.~2]{Jost06}, a smooth closed Riemannian
surface $M$ is isometric to
\begin{equation}\label{eq:M}
  M \;=\; \bigl(\,X/\Ga,\; e^{2\lambda} g_X\,\bigr),
\end{equation}
where $\chi(M) = V - E + T$ is the Euler characteristic of any
triangulation of $M$ with $V$ vertices, $E$ edges and $T$ triangles, $X$ is the flat plane $\EE$ when $\chi(M) = 0$ and
the hyperbolic plane $\HH$ when $\chi(M) < 0$, $\Ga$ is a discrete group of
isometries of $X$ acting freely on $X$, and $\lambda$ is a smooth function
on $X$ invariant under $\Ga$. For a closed orientable surface of genus $g$
one has $\chi = 2 - 2g$, and a closed nonorientable surface with $k$
cross-caps has $\chi = 2 - k$; positive genus in the title means
$\chi \le 0$. For a compact surface with boundary the same description
holds with $X$ replaced by a $\Ga$-invariant closed region
$\Omega \subseteq X$ bounded by geodesics, $M = \Omega/\Ga$; the M\"obius
band is $\Omega/\Ga$ with $\Omega = \R \times [0, b]$ and $\Ga$ generated by
a glide reflection along the strip. Throughout, $X/\Ga$ is written for
$\Omega/\Ga$ when the distinction is immaterial, and $\Omega = X$ for a
closed surface. The quotient is presented by a fundamental polygon
$F \subset \Omega$ whose sides are identified in pairs by elements of
$\Ga$, the free sides, if any, lying on $\partial\Omega$; this is the orbifold picture of a closed surface, used
for spline modeling by Wallner and Pottmann \cite{WallnerPottmann97}, who
observed that all three models carry Bernstein--B\'ezier polynomials because
their isometry groups act linearly, and continued in the rational
orbifold splines of Beccari and Prautzsch \cite{BeccariPrautzsch22}: a square for the torus and the Klein bottle, a strip
for the M\"obius strip, an octagon for the Bolza surface. This gives the
two channels of the title. Topology enters through the side identifications
of $F$, and in the constrained Bernstein--B\'ezier form of the spline space
these are additional rows of the smoothness matrix, of the same kind as the
rows across an interior edge. Geometry enters through $\lambda$, and here the dimension is decisive: in
dimension two, and only there, the Dirichlet energy is invariant under a
conformal change of metric, so the stiffness matrix is the Dirichlet matrix of the polygon
$F$ in the model metric $g_X$ for every $\lambda$, and $\lambda$ enters
where the area element does. When $X = \HH$ the model metric itself is
conformal to the flat metric of a disk chart, so even the hyperbolic
stiffness matrix is a flat Dirichlet matrix, and the hyperbolic area density
joins $e^{2\lambda}$ in the weight.

The contributions are the following.

\emph{A single discretization for all closed surfaces of positive genus,
orientable or not.} The side pairings of the fundamental polygon enter the
computation only as additional rows of the smoothness matrix, of the same
form \eqref{eq:Cr} used across an interior edge, because an isometry of the
model acts trivially on Bernstein coefficients
(Proposition~\ref{prop:coeff}); the resulting coefficient arrays are in
bijection with splines on the quotient (Theorem~\ref{thm:quotient}). Nothing
in the statement or the proof distinguishes orientation-preserving from
orientation-reversing pairings, so the torus and the Klein bottle, and the
Bolza surface and the nonorientable $N_3$, are the same computation with
different rows.

\emph{A domain carried without approximation, and a metric-independent stiffness matrix.} The polygon
and its identifications carry no discretization error at any refinement level
(Section~\ref{ssec:mesh}), so no polygonal or isoparametric surface is
introduced and the error analysis carries no geometric consistency term. The
conformal factor enters the load vector, the mean-value constraint and the
mass matrix, and nowhere else; the stiffness matrix is the model Dirichlet
matrix of the polygon, assembled once per mesh and degree and reused for
every metric on that quotient (Section~\ref{ssec:matrices}).

\emph{Error estimates with the hypotheses that quotients require.}
Theorem~\ref{thm:approx} gives the approximation property of the quotient
spline space, proved by transporting a stable local determining set through
the identification of Theorem~\ref{thm:quotient}, and
Corollary~\ref{cor:rates} the rates $d$ in energy, $d+1$ in $L^2$ and $2d$
for eigenvalues, with constants depending on the conformal factor only
through $w_{\min}$, $w_{\max}$ and $\norm{w}_{C^1}$, for a fixed quotient.
Proposition~\ref{prop:exactfacts} adds three facts that hold at every mesh
and degree: one-sidedness of the eigenvalues of the Galerkin pencil,
reproduction of the zero mode to roundoff when the constants lie in the
space, and a bound showing that replacing the weight by an approximate
factor perturbs the
whole spectrum by a relative amount uniform in the eigenvalue index.

\emph{Checks against closed-form and independent references.} The flat
quotients are tested against their closed-form spectra, the conformal ones
against Fourier--Galerkin references on the double cover, the hyperbolic
ones against the published Bolza spectrum, and the identifications
themselves against the dimension identities and the Gauss--Bonnet theorem
at four levels; a comparison with parametric surface finite elements at
equal degree isolates the treatment of the geometry as the one
difference.

The relation to the author's companion preprints is as follows. The
broken representation with smoothness as constraints and the
rank-revealing elimination are taken from \cite{Kapita26BCC}, and the
genus-zero case, in which $\Ga$ is trivial and the model is the sphere, is
\cite{Kap26genus0}. What is new here is the construction of the hyperbolic
spline spaces on side-paired polygons, the unified quotient
formulation across the flat and hyperbolic models, orientable and not
(Proposition~\ref{prop:coeff}, Theorem~\ref{thm:quotient}), the intrinsic
presentation without a polygon or a group (Section~\ref{ssec:otherdomains}),
the conformal-metric separation of geometry from topology
(Lemma~\ref{lem:transplant}) with the error analysis of
Section~\ref{sec:analysis} that rests on it, the genus ladder, the
equal-degree comparison with surface finite elements, and every experiment
on a conformal metric, including the Bolza reference computation of
Table~\ref{tab:bolza}. Neither companion preprint is a prerequisite for
this one.

Two matters are outside the scope of this paper. For a surface given only as
a triangle mesh the pair $(\Ga, \lambda)$ must be computed by discrete
uniformization, which is the subject of a companion paper; and the
dependence of the constants in Corollary~\ref{cor:rates} on the conformal
factor and on the position in the spectrum is not made explicit here.

\section{Related work}\label{sec:related}

\emph{Splines on the constant-curvature models.} Spherical
Bernstein--B\'ezier polynomials and spherical splines are due to Alfeld,
Neamtu and Schumaker \cite{AlfNS96a, AlfNS96b}, with the approximation
theory of Neamtu and Schumaker \cite{NeamtuSchumaker04} and
\cite[Ch.~13--14]{LaiSchumaker07}. That the same construction runs on all
three Cayley--Klein models, because their isometry groups act linearly, was
observed by Wallner and Pottmann \cite{WallnerPottmann97}, who also
described fundamental polygons with Poincar\'e relations and the
nonorientable words $a_1^2\cdots a_g^2$; what that paper does not contain is
the constraint machinery over a fixed triangulation, dimension results, an
approximation theory or numerics, and the present work realizes as numerical
analysis the programme it announced. The
broken Bernstein--B\'ezier representation with smoothness as linear
constraints, and the rank-revealing elimination used here, are from
\cite{Kapita26BCC}, and the genus-zero case of the present construction is
\cite{Kap26genus0}.

\emph{Finite elements on surfaces.} The standard alternative is the surface
finite element method of Dziuk \cite{Dziuk88}, surveyed in
\cite{DziukElliott13} and, with a full account of the geometric error, in
Bonito, Demlow and Nochetto \cite{BonitoDemlowNochetto20}; higher-order
parametric elements and their estimates are due to Demlow \cite{Demlow09},
and the a priori theory for the Laplace--Beltrami eigenvalue problem to
Bonito, Demlow and Owen \cite{BonitoDemlowOwen18}. In all of these the
surface is approximated and a geometric consistency error enters alongside
the Galerkin error. The construction here removes that term for the surfaces
it covers, at the price of requiring the uniformizing data as input.

\emph{Spectra as references.} The Bolza eigenvalues computed to high
precision by Strohmaier and Uski \cite{StrohmaierUski13} are the external
reference for the hyperbolic experiments, with the multiplicities
established in \cite{Jenni81, Cook18}; the Klein quartic, whose first
eigenvalue has multiplicity eight \cite{FortierBourquePetri24}, appears
here only as a second example of a side-paired polygon. The flat quotients
have elementary closed-form spectra. The Galerkin approximation theory of
symmetric eigenvalue problems used throughout is that of Babu\v{s}ka and
Osborn \cite{BabuskaOsborn91} and Boffi \cite{Boffi10}.

\section{Bernstein--B\'ezier splines on the model surfaces}\label{sec:bb}

The spline layer is the one of the genus-zero paper with the sphere replaced
by the plane or the hyperboloid. We recall only what the quotient
construction uses.

\subsection{The three models and their barycentric coordinates}

Let $Q_\kappa = \operatorname{diag}(\kappa, 1, 1)$ and
$\ip{x}{y}_\kappa = x^\top Q_\kappa y$ on $\R^3$. The three model surfaces
are the quadrics $X_\kappa = \{x : \ip{x}{x}_\kappa = \kappa,\ x_0 > 0\}$:
the unit sphere for $\kappa = 1$, the upper sheet of the hyperboloid
$-x_0^2 + x_1^2 + x_2^2 = -1$ for $\kappa = -1$, and, for $\kappa = 0$, the
plane $x_0 = 1$, which carries the flat metric. Their isometry groups act
linearly on $\R^3$, by $O(3)$, $O^+(2,1)$ and the affine group of the plane
written as $3\times3$ matrices fixing $x_0$, and this is the reason the
Bernstein--B\'ezier apparatus survives on all three: a linear map carries
homogeneous polynomials to homogeneous polynomials.

For a geodesic triangle $T = \langle v_1, v_2, v_3\rangle \subset X_\kappa$
with $V = [v_1\, v_2\, v_3]$ nonsingular, the barycentric coordinates of
$x \in X_\kappa$ are the solution $b(x)$ of $V b = x$, linear in $x$, and
the Bernstein basis of degree $d$ is
\begin{equation}\label{eq:bern}
  B^d_{ijk}(x) = \frac{d!}{i!\,j!\,k!}\, b_1(x)^i\, b_2(x)^j\, b_3(x)^k,
  \qquad i + j + k = d,
\end{equation}
the restriction to $X_\kappa$ of a homogeneous trivariate polynomial. For
$\kappa = 0$ the coordinates satisfy $b_1 + b_2 + b_3 = 1$ and
\eqref{eq:bern} is the classical planar basis. For $\kappa \ne 0$ the sum
$b_1 + b_2 + b_3$ is not $1$, the space $\mathcal B_d$ spanned by
\eqref{eq:bern} contains the constants if and only if $d$ is even, and this
parity restriction governs the choice of degree for scalar problems on the
sphere and the hyperboloid \cite{Kap26genus0}. On the plane every
degree contains the constants.

\subsection{Domain points, B-coefficients and smoothness conditions}
\label{ssec:smooth}

We use the notation of Lai and Schumaker \cite{LaiSchumaker07} throughout.
For a triangle $T = \langle v_1, v_2, v_3\rangle$ of $X_\kappa$ the domain
points of degree $d$ are
\begin{equation}\label{eq:dompts}
  \mathcal D_{d,T} = \Bigl\{\, \xi^T_{ijk} = \frac{i v_1 + j v_2 + k v_3}{d}
  \;:\; i + j + k = d \,\Bigr\},
\end{equation}
and every $p \in \mathcal B_d(T)$ has a unique B-form
$p = \sum_{i+j+k=d} c^T_{ijk} B^d_{ijk}$ with the B-coefficients $c^T_{ijk}$
attached to the domain points $\xi^T_{ijk}$. For a triangulation $\tri$ we
write $\mathcal D_{d,\tri} = \bigcup_T \mathcal D_{d,T}$, and the space of
piecewise elements with no continuity imposed is
$S^{-1}_d(\tri)$, of dimension $N = \binom{d+2}{2}\abs{\tri}$; its elements
are in bijection with the vectors $c = (c^T_{ijk})$ of B-coefficients, which
we call the broken coefficient vector. The spline spaces are
\begin{equation}\label{eq:Srddef}
  S^r_d(\tri) = \{ s \in C^r : s|_T \in \mathcal B_d(T)
  \text{ for all } T \in \tri \} \subset S^{-1}_d(\tri) .
\end{equation}

Membership in $S^r_d(\tri)$ is a set of linear conditions on $c$, one family
per interior edge. Let $e = \langle v_2, v_3\rangle$ be shared by
$T = \langle v_1, v_2, v_3\rangle$ and
$\widetilde T = \langle v_4, v_3, v_2\rangle$, and write $c^T_{ijk}$ and
$c^{\widetilde T}_{ijk}$ for the two sets of B-coefficients. Then $s$ is
$C^r$ across $e$ if and only if
\begin{equation}\label{eq:Cr}
  c^{\widetilde T}_{\rho j k}
  \;=\; \sum_{\nu + \mu + \kappa = \rho}
        c^{T}_{\nu,\, j+\mu,\, k+\kappa}\;
        B^{\rho}_{\nu\mu\kappa}(v_4),
  \qquad \rho = 0, \ldots, r, \quad j + k = d - \rho,
\end{equation}
where $B^{\rho}_{\nu\mu\kappa}(v_4)$ is the Bernstein basis polynomial of
degree $\rho$ associated with $T$, evaluated at the fourth vertex $v_4$
\cite[Thm.~2.28]{LaiSchumaker07} in the plane and
\cite[Thm.~13.30]{LaiSchumaker07} on the sphere; the hyperboloid is the
same computation with $Q_\kappa$ in place of the Euclidean form, since the
proof lifts the two pieces to homogeneous polynomials on the cones over $T$
and $\widetilde T$ and matches their derivatives across the plane through
the origin and $e$. In the plane the barycentric coordinates of $v_4$ sum to
one and \eqref{eq:Cr} is the classical condition; on the sphere and the
hyperboloid they do not, and \eqref{eq:Cr} holds unchanged. The condition
for $\rho = 0$ is the equality of the $d+1$ B-coefficients on $e$, that is
continuity, and each further $\rho$ ties the $\rho$-th row of coefficients
of $\widetilde T$ parallel to $e$ to the first $\rho+1$ rows of $T$. The
only geometric input is the position of $v_4$ in the barycentric
coordinates of $T$.

Stacking \eqref{eq:Cr} over all interior edges and all $\rho \le r$ gives
the smoothness matrix $J = J^{(r)}_d(\tri) \in \R^{m\times N}$, so that
\begin{equation}\label{eq:Srd}
  S^r_d(\tri) = \{\, s \in S^{-1}_d(\tri) : J c = 0 \,\},
  \qquad \dim S^r_d(\tri) = N - \rank J .
\end{equation}
The rows of $J$ are not independent, since the conditions around a vertex
are related, and no attempt is made to select an independent subset; the
rank is computed. A matrix $Z$ with $\range Z = \ker J$ and full column rank
is built once by sparse rank-revealing elimination in a locality order
\cite{Kapita26BCC, Kap26genus0}, so that $c = Z\hat c$ parametrizes the
spline space by unconstrained coefficients $\hat c$. In the language of
\cite[Ch.~5]{LaiSchumaker07} the columns of $Z$ extend the coefficients on a
minimal determining set of $S^r_d(\tri)$ to all of $\mathcal D_{d,\tri}$,
and the locality order is what keeps that extension local, hence $Z$ sparse
with a level-independent stencil (Section~\ref{ssec:cond}).

\subsection{Gradients and the model Laplacian}\label{ssec:lap}

Assembly needs the gradient of a Bernstein polynomial and, for the
fourth-order remarks, the model Laplacian; both are algebraic in the
coefficients. Let $P$ be the homogeneous degree-$d$ polynomial on $\R^3$
whose restriction to $X_\kappa$ is the spline piece, written in the
Bernstein form \eqref{eq:bern} with $b = V^{-1}x$. Differentiating in $x$,
\begin{equation}\label{eq:gradmatrix}
  \nabla_x P(x) = V^{-\top}\!
  \begin{bmatrix} \partial P/\partial b_1\\ \partial P/\partial b_2\\
  \partial P/\partial b_3\end{bmatrix},
\end{equation}
by the chain rule with $b = V^{-1}x$, and each $\partial P/\partial b_i$ is
again a Bernstein form, of degree $d-1$, whose coefficients are
$d\,c_{\beta + e_i}$ for $\abs{\beta} = d-1$, the factor $d$ coming from
$\partial B^d_\alpha/\partial b_i = d\,B^{d-1}_{\alpha - e_i}$; so the map
from the coefficients of $P$ to those of its three partial derivatives is a
sparse matrix with one nonzero entry per row. The vector
\eqref{eq:gradmatrix} is the Euclidean coordinate gradient of the
homogeneous extension of $P$ to $\R^3$. The tangential gradient
on the model is the ambient gradient with its normal part removed,
\begin{equation}\label{eq:tangrad}
  \nabla_{X} P(x) = \bigl(Q_\kappa - \kappa\, x\, x^\top\bigr)
  \nabla_x P(x), \qquad x \in X_\kappa,\ \kappa = \pm1,
\end{equation}
obtained by raising the index with $Q_\kappa^{-1} = Q_\kappa$, which turns
the coordinate gradient into the gradient for the form
$\ip{\cdot}{\cdot}_\kappa$, and then removing the normal component along
$x$, the projector onto the tangent plane $\{\xi : \ip{x}{\xi}_\kappa = 0\}$
being $\xi \mapsto \xi - \kappa\, x\ip{x}{\xi}_\kappa$. For $\kappa = 1$ this
is $(I - xx^\top)\nabla_x P$, the usual spherical gradient; for $\kappa = -1$
it is $(Q_{-1} + xx^\top)\nabla_x P$, which is tangent to the hyperboloid
and whose inner product with itself under $\ip{\cdot}{\cdot}_{-1}$ is
positive. For $\kappa = 0$ the plane $x_0 = 1$ is flat and the planar
gradient is the last two components of \eqref{eq:gradmatrix}. The stiffness integrand of \eqref{eq:elem} is
$\ip{\nabla_X B^d_\alpha}{\nabla_X B^d_\beta}_X$ with the inner product
of $Q_\kappa$, evaluated at the quadrature points. The model
Laplace--Beltrami operator acts on the Bernstein form by
\begin{equation}\label{eq:lap}
  \Delta_{X_\kappa} P = \operatorname{tr}\bigl(W\,\mathrm{Hess}_b P\bigr)
  - \kappa\, d(d+1)\, P, \qquad W = V^{-1} Q_\kappa V^{-\top},
\end{equation}
with no metric evaluation and no Christoffel symbols; the sign of the
zeroth-order term is fixed by the degree-one eigenfunctions of the model,
$\Delta_{\sphere} x_3 = -2x_3$ on the sphere and $\Delta_{\HH} x_0 = +2x_0$
on the hyperboloid, and the term is absent in the plane, where
\eqref{eq:lap} is the classical Bernstein Laplacian.

\subsection{Integration: closed forms on the plane, quadrature on the
hyperboloid}\label{ssec:quad}

On the plane every integral in the assembly has a closed form. Products of
Bernstein polynomials are Bernstein polynomials,
$B^d_\alpha B^p_\gamma = \binom{\alpha+\gamma}{\alpha}\binom{d+p}{d}^{-1}
B^{d+p}_{\alpha+\gamma}$ with multi-index binomials, and
$\int_T B^m_\mu\,dA = \abs{T}/\binom{m+2}{2}$, so
\begin{equation}\label{eq:bbint}
  \int_T B^d_\alpha B^d_\beta\,dA
  = \frac{\abs{T}}{\binom{2d}{d}\binom{2d+2}{2}}\binom{\alpha+\beta}{\alpha},
\end{equation}
and the stiffness integrand, a product of two Bernstein forms of degree
$d-1$ by \eqref{eq:gradmatrix}, is of the same kind. A weight enters in
closed form once it is a Bernstein form: replacing $w$ by its $C^0$
Bernstein interpolant $\widehat w$ of degree $p$ on the same triangulation
makes $\int_T \widehat w B^d_\alpha B^d_\beta$ a sum of terms
\eqref{eq:bbint} with $2d + p$ in place of $2d$, and the load vector with
$\widehat{wf}$ likewise. The sums over the weight's coefficients factorize
over the three barycentric components, and the Bernstein moment recursion
of Ainsworth, Andriamaro and Davydov \cite{AinsworthAD11} assembles the
weighted matrices in $O(d^4)$ operations per triangle, the number of
entries; see also Kirby \cite{Kirby11}. The flat experiments of
Section~\ref{sec:numerics} were run with the Gauss rule below and
reproduced with this closed-form assembly, and the difference between the
two is the interpolation error of the weight, reported in
Section~\ref{ssec:num-dtorus} as the $\delta$ of
Proposition~\ref{prop:exactfacts}(iii).

On the hyperboloid no closed form is available. In the Klein chart, the
central projection $x \mapsto y = (x_1/x_0, x_2/x_0)$ of the upper sheet
onto the unit disk, geodesics are straight chords and geodesic triangles are
Euclidean triangles, but a Bernstein form is $(1-\abs{y}^2)^{-d/2}$ times a
polynomial and the area density is $(1-\abs{y}^2)^{-3/2}$, so the mass
integrand is a polynomial times $(1-\abs{y}^2)^{-d-3/2}$ and the stiffness
integrand carries the same algebraic factor; these are not elementary
integrals. They are computed by a conical Gauss product rule, a tensor rule
on the square mapped to the reference triangle by the Duffy transformation
\cite{Duffy82}, with $q$ points per direction. The integrand is analytic on
the polygon and its nearest singularity lies on the unit circle, so the
rule converges geometrically, with relative error $O(\rho^{-2q})$ for a
$\rho > 1$ fixed by the distance from the Klein-chart image of $F$ to the
circle; the density is steep near the boundary of the polygon, so the
coarse triangles need a higher-order rule than their size suggests, the
convergence of the rule is reported in Table~\ref{tab:gb}, and $q = d + 4$
points per direction are used unless stated otherwise. Two details of the
rule matter for this integrand. The collapsed vertex of the Duffy map is
placed at the corner of the triangle farthest from the origin, where the
density is largest, since the map clusters its points there. And
Gauss--Legendre is kept in the collapsed direction: the Jacobian $(1-u)$
of the map is a Jacobi weight and could be absorbed by a Gauss--Jacobi
rule \cite{KarniadakisSherwin05}, which gains a degree for a smooth
integrand, but on the Bolza octagon the Legendre rule gives an area defect
two to three times smaller at every $q$ from $8$ to $32$, because its
points lie closer to the corner where the integrand grows; the criterion
for this integrand is the distance of the nodes to the singularity, and
the Jacobi rule moves them away from it. The remark after
Proposition~\ref{prop:exactfacts} says how the quadrature error propagates
to the computed spectrum.

\section{Topology: fundamental polygons and their identifications}\label{sec:topology}

This section contains everything that depends on the surface's topology and
nothing that depends on its geometry. Its output is the smoothness matrix
$J$ of the quotient, and its check is the Gauss--Bonnet theorem, applied in
the model metric where no conformal factor has yet entered.

\subsection{Flat quotients: torus, Klein bottle, M\"obius strip}\label{ssec:flat}

\begin{figure}[htbp]
\centering
\begin{minipage}[t]{0.235\textwidth}\centering\includegraphics[width=\linewidth]{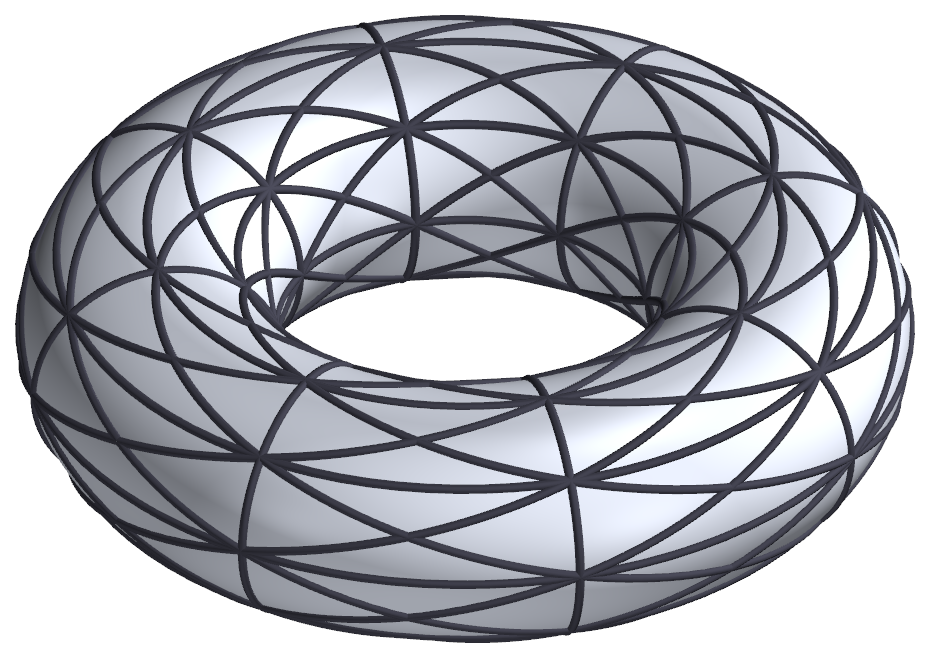}\\[2pt]{\small torus of revolution, $R = 2$, $r = 0.8$, modulus $\tau = 0.436\,i$}\end{minipage}\hfill
\begin{minipage}[t]{0.235\textwidth}\centering\includegraphics[width=\linewidth]{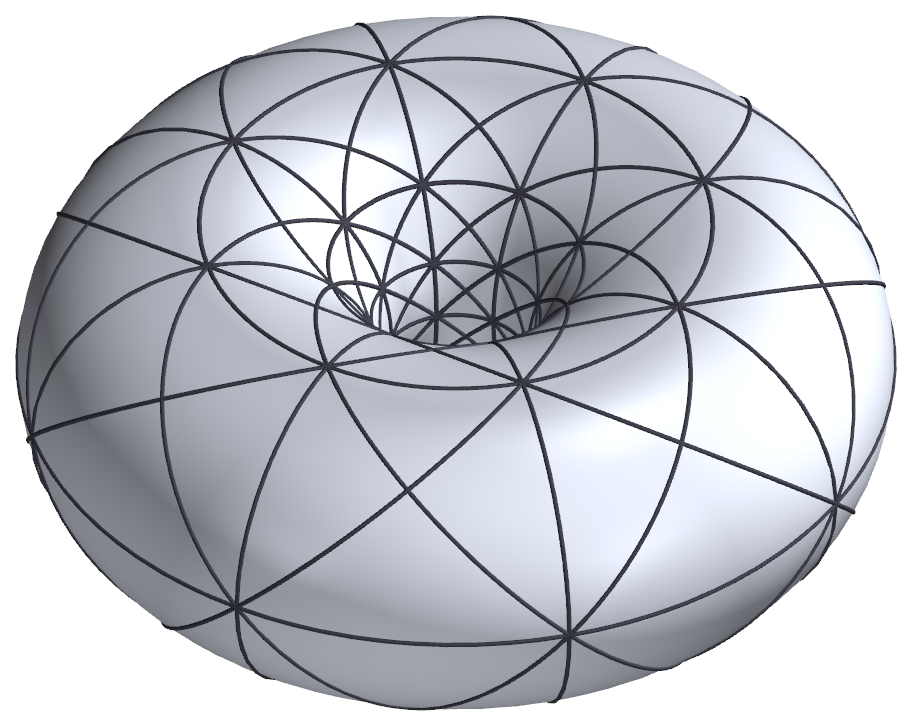}\\[2pt]{\small Clifford torus, $R = r\sqrt2$, $\tau = i$}\end{minipage}\hfill
\begin{minipage}[t]{0.235\textwidth}\centering\includegraphics[width=\linewidth]{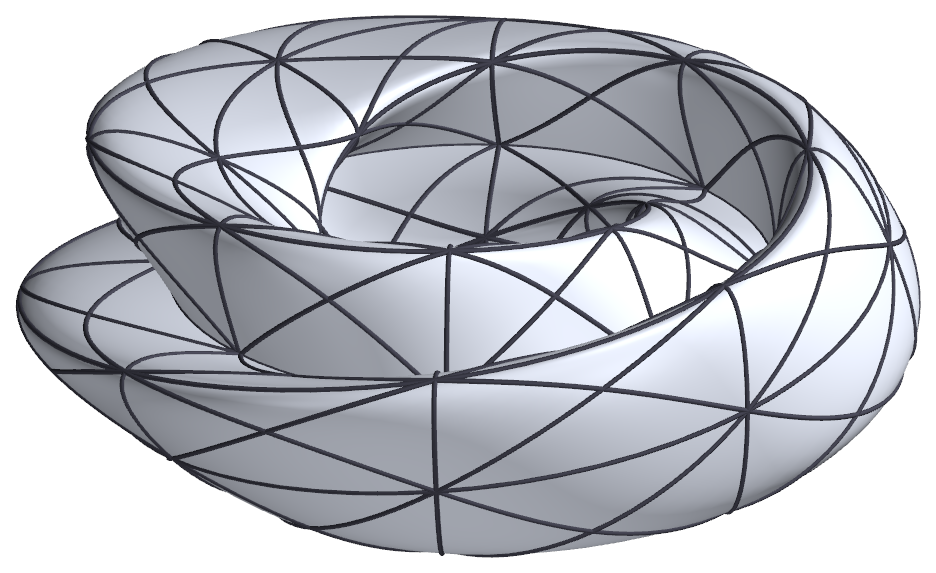}\\[2pt]{\small Klein bottle, figure-eight immersion}\end{minipage}\hfill
\begin{minipage}[t]{0.235\textwidth}\centering\includegraphics[width=\linewidth]{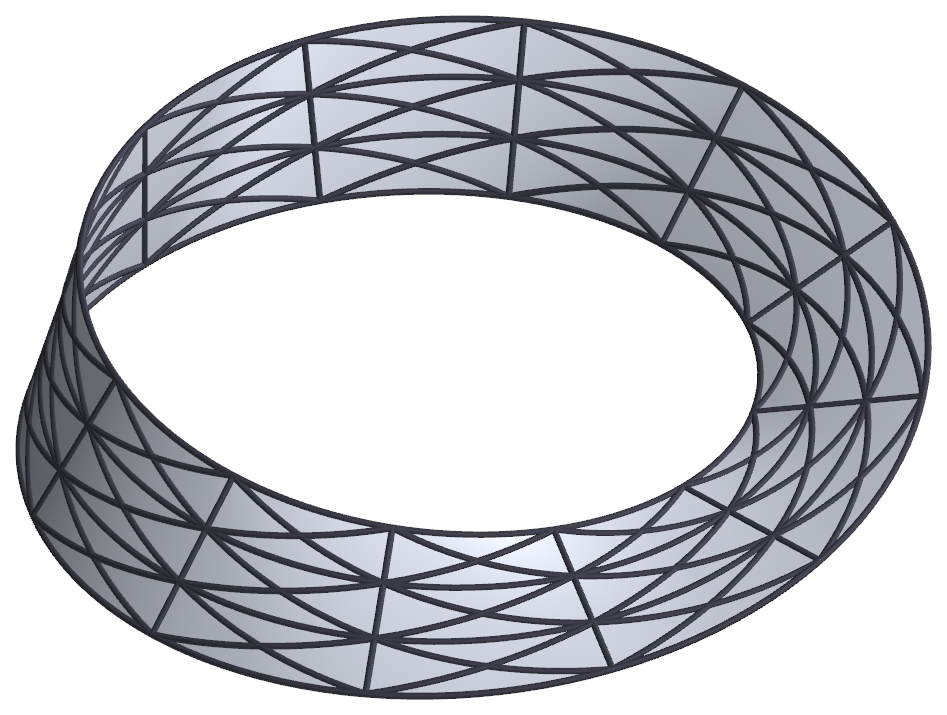}\\[2pt]{\small M\"obius band, one boundary circle}\end{minipage}
\caption{The flat quotients with the criss-cross mesh of the square carried
through an embedding or immersion of $\R^3$, for display. The computation
takes place on the square $F$ with the identifications
\eqref{eq:flatpair}, and the surface enters only through the conformal
factor of Section~\ref{sec:geometry}; the two tori are embedded and their
conformal factors are given by \eqref{eq:torusw}, the Klein bottle and the
M\"obius band admit no embedding in $\R^3$ and are drawn as an immersion and
a half-twisted band.}
\label{fig:gallery}
\end{figure}

Let $F = [0, a] \times [0, b]$ in the plane. A side pairing of a polygon
$F$ is an involution $\sigma$ on its sides together with, for each side
$s$, an isometry $\gamma_s$ of the model carrying $s$ onto $\sigma(s)$ and
$F$ onto the copy of $F$ on the far side of $\sigma(s)$; identifying $x$
with $\gamma_s x$ for every $s$ produces the quotient surface, and the
group $\Ga$ generated by the $\gamma_s$ acts on the model with $F$ as a
fundamental domain. Written as maps of the plane, the identifications
are
\begin{equation}\label{eq:flatpair}
\begin{array}{lll}
  \text{torus} & \gamma_1(x_1,x_2) = (x_1 + a,\ x_2), & \gamma_2(x_1,x_2) = (x_1,\ x_2 + b),\\[2pt]
  \text{Klein bottle} & \gamma_1(x_1,x_2) = (x_1 + a,\ x_2), & \gamma_2(x_1,x_2) = (a - x_1,\ x_2 + b),\\[2pt]
  \text{M\"obius strip} & \gamma_1(x_1,x_2) = (x_1 + a,\ b - x_2), & x_2 = 0,\, b \text{ free},
\end{array}
\end{equation}
so that $\gamma_1$ pairs the left side with the right and $\gamma_2$ the
bottom with the top. The maps $\gamma_2$ of the Klein bottle and
$\gamma_1$ of the M\"obius strip are glide reflections, compositions of a
translation with a reflection in a line parallel to it; they reverse
orientation, which is what makes those two surfaces nonorientable. The group $\Ga$ is generated by the pairings, and
$F$ is a fundamental domain for its action on $\Omega$, its $\Ga$-images
covering $\Omega$, the whole plane for the torus and the Klein bottle and
the strip $\R\times[0,b]$ for the M\"obius band, and meeting only along
their boundaries. The triangulations used
below are criss-cross meshes: the square is divided into $n \times n$
congruent cells and each cell into four triangles by its two diagonals, a
choice symmetric under the reflections appearing in \eqref{eq:flatpair} and
therefore compatible with the pairings in the sense of
Section~\ref{ssec:mesh}. The Euler characteristic is
zero in all three cases, the torus and Klein bottle being closed and the
M\"obius strip having one boundary circle. Figure~\ref{fig:gallery} shows
the torus and the Klein bottle as spline surfaces in $\R^3$, and
Figure~\ref{fig:schematic} the identified square with its periodic
triangulation; the mesh is a structured triangulation of $F$ whose
boundary vertices correspond under \eqref{eq:flatpair}, which for the
reflecting pairings means a mesh symmetric under $x_1 \mapsto a - x_1$ or
$x_2 \mapsto b - x_2$.

\begin{figure}[htbp]
\centering
\begin{tikzpicture}[scale=1.0,
  seam/.style={very thick},
  arr/.style={-{Stealth[length=2.2mm]}},
  dpt/.style={circle,fill=black,inner sep=0.9pt},
  dptb/.style={circle,draw=black,thick,fill=white,inner sep=1.1pt}]

\begin{scope}[shift={(0,0)}]
  \def\L{3.2}
  \foreach \i in {0,...,4}{
    \draw[gray!55,thin] (\i*\L/4,0) -- (\i*\L/4,\L);
    \draw[gray!55,thin] (0,\i*\L/4) -- (\L,\i*\L/4);}
  \foreach \i in {0,...,3}{\foreach \j in {0,...,3}{
    \draw[gray!55,thin] (\i*\L/4,\j*\L/4) -- (\i*\L/4+\L/4,\j*\L/4+\L/4);
    \draw[gray!55,thin] (\i*\L/4+\L/4,\j*\L/4) -- (\i*\L/4,\j*\L/4+\L/4);}}
  \draw[seam] (0,0) -- (\L,0);  \draw[seam] (0,\L) -- (\L,\L);
  \draw[seam] (0,0) -- (0,\L);  \draw[seam] (\L,0) -- (\L,\L);
  \draw[arr] (0.40*\L,0) -- (0.60*\L,0);   \node at (0.5*\L,-0.28) {$s_1$};
  \draw[arr] (0.40*\L,\L) -- (0.60*\L,\L); \node at (0.5*\L,\L+0.28) {$s_3$};
  \draw[arr] (0,0.40*\L) -- (0,0.60*\L);   \node at (-0.28,0.5*\L) {$s_4$};
  \draw[arr] (\L,0.40*\L) -- (\L,0.60*\L); \node at (\L+0.28,0.5*\L) {$s_2$};
  \node[align=center] at (0.5*\L,-1.05) {(a) torus\\[-1pt]{\footnotesize $\gamma_1(s_4)=s_2$,\; $\gamma_2(s_1)=s_3$}};
\end{scope}

\begin{scope}[shift={(5.0,0)}]
  \def\L{3.2}
  \foreach \i in {0,...,4}{
    \draw[gray!55,thin] (\i*\L/4,0) -- (\i*\L/4,\L);
    \draw[gray!55,thin] (0,\i*\L/4) -- (\L,\i*\L/4);}
  \foreach \i in {0,...,3}{\foreach \j in {0,...,3}{
    \draw[gray!55,thin] (\i*\L/4,\j*\L/4) -- (\i*\L/4+\L/4,\j*\L/4+\L/4);
    \draw[gray!55,thin] (\i*\L/4+\L/4,\j*\L/4) -- (\i*\L/4,\j*\L/4+\L/4);}}
  \draw[seam] (0,0) -- (\L,0);  \draw[seam] (0,\L) -- (\L,\L);
  \draw[seam] (0,0) -- (0,\L);  \draw[seam] (\L,0) -- (\L,\L);
  \draw[arr] (0.40*\L,0) -- (0.60*\L,0);
  \draw[arr] (0.60*\L,\L) -- (0.40*\L,\L);
  \draw[arr] (0,0.40*\L) -- (0,0.60*\L);
  \draw[arr] (\L,0.40*\L) -- (\L,0.60*\L);
  \node[align=center] at (0.5*\L,-1.05) {(b) Klein bottle\\[-1pt]{\footnotesize $\gamma_2$ a glide reflection}};
\end{scope}

\begin{scope}[shift={(0.9,-7.2)},scale=1.25]
  \coordinate (v2) at (2.6,0);
  \coordinate (v3) at (2.6,2.6);
  \coordinate (v1) at (0.7,1.3);
  \coordinate (v4) at (4.5,1.3);
  \fill[blue!6] (v1) -- (v2) -- (v3) -- cycle;
  \fill[red!5]  (v4) -- (v3) -- (v2) -- cycle;
  \draw (v1) -- (v2) -- (v3) -- cycle;
  \draw (v4) -- (v3) -- (v2) -- cycle;
  \draw[seam] (v2) -- (v3);
  \node[below left] at (v1) {$v_1$};
  \node[below] at (v2) {$v_2$};
  \node[above] at (v3) {$v_3$};
  \node[below right] at (v4) {$\gamma_s v_4$};
  \node at (1.55,1.3) {$T$};
  \node at (3.65,1.3) {$\gamma_s\widetilde T$};
  \node[fill=white,inner sep=1pt,font=\footnotesize] at (2.30,2.10) {$e$};
  \foreach \a/\b/\c in {1/0/0, 0.6667/0.3333/0, 0.6667/0/0.3333,
                        0.3333/0.6667/0, 0.3333/0.3333/0.3333, 0.3333/0/0.6667,
                        0/1/0, 0/0.6667/0.3333, 0/0.3333/0.6667, 0/0/1}
    \node[dpt] at ($ \a*(v1) + \b*(v2) + \c*(v3) $) {};
  \foreach \a/\b/\c in {1/0/0, 0.6667/0.3333/0, 0.6667/0/0.3333,
                        0.3333/0.6667/0, 0.3333/0.3333/0.3333, 0.3333/0/0.6667,
                        0/1/0, 0/0.6667/0.3333, 0/0.3333/0.6667, 0/0/1}
    \node[dpt] at ($ \a*(v4) + \b*(v3) + \c*(v2) $) {};
  \foreach \a/\b/\c in {0/1/0, 0/0.6667/0.3333, 0/0.3333/0.6667, 0/0/1,
                        0.3333/0.6667/0, 0.3333/0.3333/0.3333, 0.3333/0/0.6667}
    \node[dptb] at ($ \a*(v1) + \b*(v2) + \c*(v3) $) {};
  \foreach \a/\b/\c in {0.3333/0.6667/0, 0.3333/0.3333/0.3333, 0.3333/0/0.6667}
    \node[dptb] at ($ \a*(v4) + \b*(v3) + \c*(v2) $) {};
  \begin{scope}[shift={(-3.4,3.2)}]
    \coordinate (w2) at (0.9,0); \coordinate (w3) at (0.9,1.6);
    \coordinate (w4) at (2.0,0.8);
    \fill[red!5] (w4) -- (w3) -- (w2) -- cycle;
    \draw[dashed,gray] (w4) -- (w3) -- (w2) -- cycle;
    \draw[seam,gray] (w2) -- (w3);
    \node[gray,font=\footnotesize] at (1.35,0.8) {$\widetilde T$};
    \node[gray,anchor=east,font=\footnotesize] at (0.8,0.8) {far side of $F$:};
  \end{scope}
  \draw[arr,gray,thick] (-1.5,2.95) to[out=-35,in=155] (3.5,2.25);
  \node[gray] at (0.9,3.2) {\footnotesize $\gamma_s$, a side pairing};
  \node[anchor=north,align=center] at (2.6,-0.55)
    {(c) the conditions \eqref{eq:Cr} across a paired edge, $d = 3$, $r = 1$\\[4pt]
     $c^{\gamma_s\widetilde T}_{\rho j k}
      = \displaystyle\sum_{\nu+\mu+\kappa=\rho}
        c^{T}_{\nu,\,j+\mu,\,k+\kappa}\; B^{\rho}_{\nu\mu\kappa}(\gamma_s v_4),
      \qquad \rho = 0,\dots,r,\quad j+k = d-\rho$};
\end{scope}
\end{tikzpicture}
\caption{Topology as rows of the smoothness matrix. (a) and (b): the square
$F$ with its criss-cross triangulation $\tri$ and the side pairings
\eqref{eq:flatpair}, whose only difference is the direction of one arrow;
reversing it turns the torus into the Klein bottle and the group into one
containing a glide reflection. (c): the conditions \eqref{eq:Cr} across a
paired edge, drawn with the domain points $\mathcal D_{3,T}$ and the shared edge
$e = \langle v_2, v_3\rangle$. The neighboring triangle $\widetilde T$
sits at the far side of $F$ and is transported by the pairing $\gamma_s$ before the conditions are written;
by Proposition~\ref{prop:coeff} its B-coefficients are carried unchanged,
so the paired rows have the same form as interior ones and the isometry
enters only through the position of $\gamma_s v_4$. Open circles mark the
coefficients tied by the $C^1$ conditions, the two rows nearest the edge in
$T$ and the first two rows in $\gamma_s\widetilde T$.}
\label{fig:schematic}
\end{figure}

\subsection{Hyperbolic quotients: side-paired polygons}\label{ssec:hyp}

\begin{figure}[htbp]
\centering
\begin{minipage}[t]{0.58\textwidth}\centering\includegraphics[width=\linewidth]{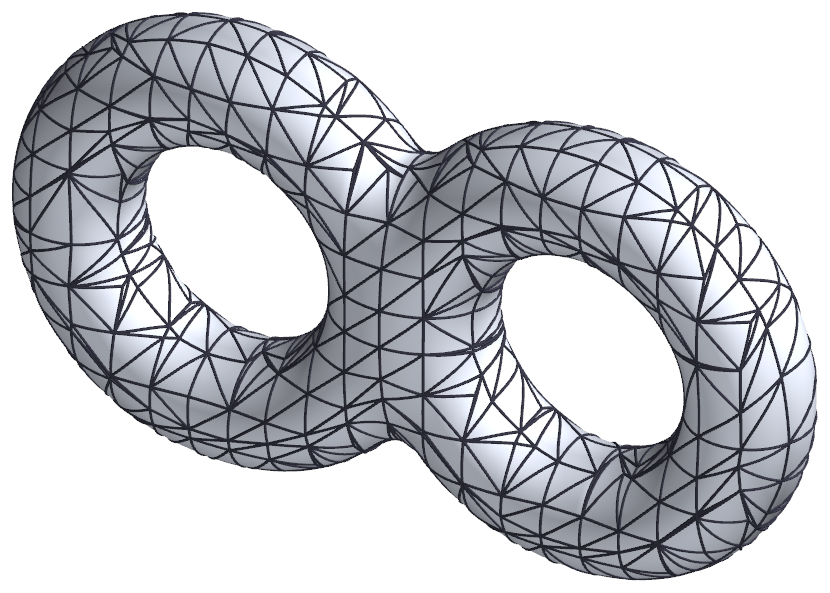}\\[2pt]{\small a pretzel in $\R^3$, genus two, with a surface-conforming mesh of $585$ vertices and $1184$ curved triangles}\end{minipage}
\caption{A closed genus-two surface embedded in $\R^3$ with the metric
induced from space, meshed. This is the setting of the surface finite
element method \cite{Dziuk88, DziukElliott13, BonitoDemlowNochetto20}, in
which the surface is approximated by the mesh and a geometric consistency
error enters the analysis. The hyperbolic quotients of this section carry
curvature $-1$ and admit no $C^2$ isometric embedding, so a picture of
this kind exists for the pretzel and not for the Bolza surface.}
\label{fig:pretzel}
\end{figure}

\begin{figure}[htbp]
\centering
\begin{minipage}[t]{0.31\textwidth}\centering\includegraphics[width=\linewidth]{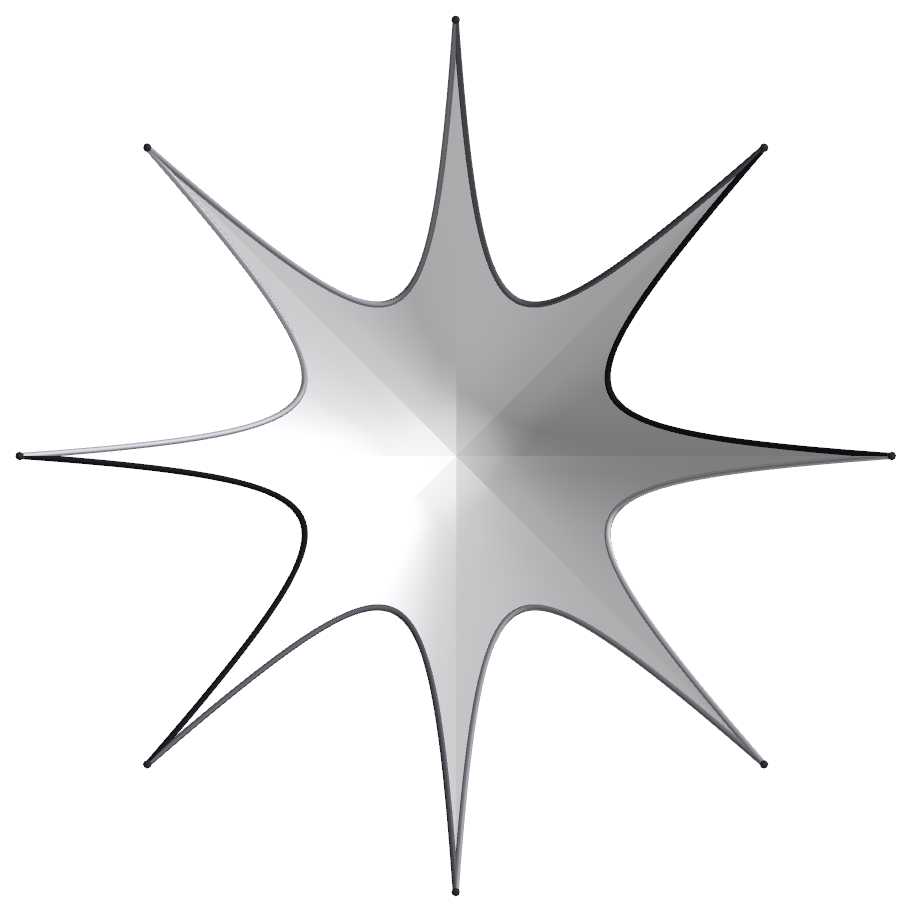}\\[2pt]{\small Bolza surface, genus $2$: octagon, opposite sides paired}\end{minipage}\hfill
\begin{minipage}[t]{0.31\textwidth}\centering\includegraphics[width=\linewidth]{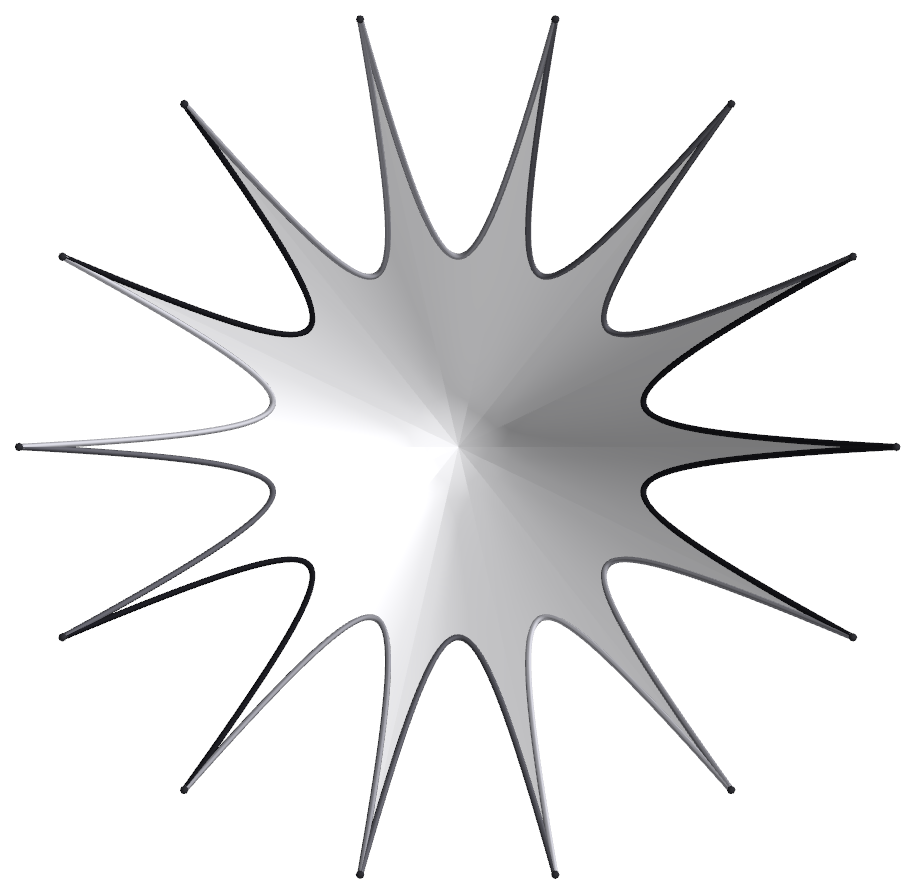}\\[2pt]{\small Klein quartic, genus $3$: $14$-gon, Klein's pairing}\end{minipage}\hfill
\begin{minipage}[t]{0.31\textwidth}\centering\includegraphics[width=\linewidth]{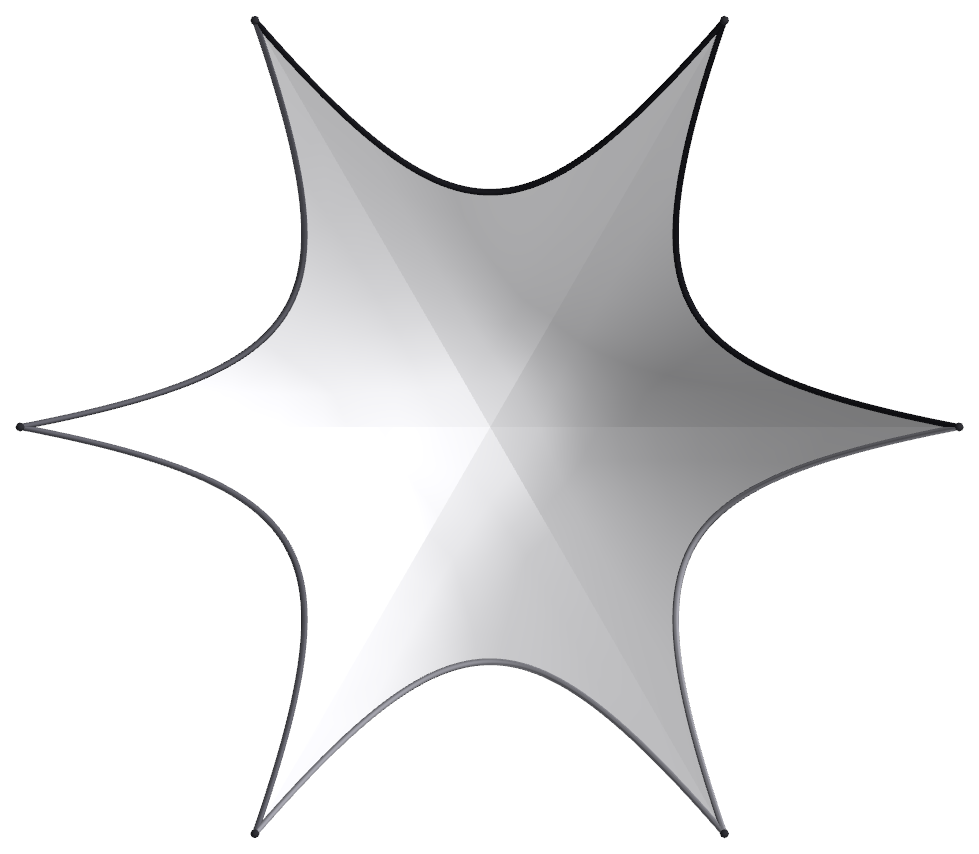}\\[2pt]{\small $N_3$, nonorientable, $\chi = -1$: hexagon, word $aabbcc$}\end{minipage}
\caption{Fundamental polygons on the hyperboloid, viewed along the $x_0$
axis in orthographic projection so that the geodesic sides bow toward the
apex. The pairing pattern, not only the polygon, fixes the surface.}
\label{fig:polygons}
\end{figure}

Let $\Ga < \operatorname{Isom}(\HH)$ be torsion free, discrete and
cocompact \cite[Ch.~6]{Katok92}. If $\Ga \subset SO^+(2,1)$ the quotient is orientable of genus
$g \ge 2$ and $\Ga$ is a Fuchsian group; otherwise the quotient is
nonorientable. A geodesic fundamental polygon $F$ with $n$ sides and a
side pairing $\sigma$, an involution on the sides together with an isometry
$\gamma_s \in \Ga$ carrying side $s$ onto side $\sigma(s)$, presents the
quotient when the hypotheses of the Poincar\'e polygon theorem hold
\cite[Ch.~13]{Ratcliffe19}: the pairings match endpoints, and around every
cycle of identified corners the interior angles sum to $2\pi$ and the
product of the pairings along the cycle is the identity. The regular
octagon with opposite sides paired, all angles $\pi/4$, presents the Bolza
surface of genus two \cite{Bolza87}; a regular $14$-gon with Klein's
pairing presents the Klein quartic of genus three \cite{Klein1878}; a hexagon with the pairing word $aabbcc$
presents the nonorientable surface $N_3$ of Euler characteristic $-1$
(Figure~\ref{fig:polygons}). The orientable ones embed smoothly in
$\R^3$, a genus-two surface as a pretzel, and the nonorientable $N_3$
immerses but does not embed; none embeds isometrically: a closed surface in $\R^3$ has a point of positive Gauss
curvature, at which a circumscribed sphere touches it, so by Hilbert's
theorem no closed hyperbolic surface admits a $C^2$ isometric embedding
\cite[Ch.~5]{doCarmo76}. The figures therefore show the fundamental domain
on the hyperboloid rather than a surface in space, and
Figure~\ref{fig:pretzel} shows what the surface finite element method
meshes instead; the computation never uses an embedding.

 The pairing pattern, not only the polygon,
fixes the surface: the $14$-gon with opposite sides paired is a different
genus-three surface from the Klein quartic.

\begin{figure}[htbp]
\centering
\begin{tikzpicture}[scale=1.0,
  arr/.style={-{Stealth[length=2.2mm]}},
  cyc/.style={gray,-{Stealth[length=1.8mm]},thick}]
\begin{scope}
  \def\Rr{2.5}
  \foreach \i in {0,...,7} {
    \coordinate (P\i) at ({\Rr*cos(90+45*\i)},{\Rr*sin(90+45*\i)});}
  \foreach \i in {0,...,7} {
    \pgfmathtruncatemacro{\j}{mod(\i+1,8)}
    \draw[thick] (P\i) -- (P\j);}
  \foreach \i in {0,...,7} {
    \pgfmathtruncatemacro{\j}{mod(\i+1,8)}
    \pgfmathtruncatemacro{\lab}{\i+1}
    \coordinate (m\i) at ($ (P\i)!0.5!(P\j) $);
    \draw[arr,thick] ($ (P\i)!0.40!(P\j) $) -- ($ (P\i)!0.60!(P\j) $);
    \node at ($ (m\i)!-0.16!({\Rr*cos(90+45*\i+22.5)},{\Rr*sin(90+45*\i+22.5)}) $) {};
    \node[font=\small] at ({1.20*\Rr*cos(112.5+45*\i)},{1.20*\Rr*sin(112.5+45*\i)}) {$s_{\lab}$};}
  \node[font=\small,align=center] at (0,-0.15)
    {$\gamma_j(s_j) = s_{j+4}$\\[1pt] $j = 1,\dots,4$};
  \node at (0,-3.35) {(a) the Bolza octagon and its side pairing};
\end{scope}
\begin{scope}[shift={(7.2,0)}]
  \def\Rr{2.5}
  \foreach \i in {0,...,7} {
    \coordinate (Q\i) at ({\Rr*cos(90+45*\i)},{\Rr*sin(90+45*\i)});}
  \foreach \i in {0,...,7} {
    \pgfmathtruncatemacro{\j}{mod(\i+1,8)}
    \draw[gray!60] (Q\i) -- (Q\j);}
  \foreach \i in {0,...,7} {
    \pgfmathtruncatemacro{\lab}{\i+1}
    \fill (Q\i) circle (1.6pt);
    \node[font=\small] at ({1.16*\Rr*cos(90+45*\i)},{1.16*\Rr*sin(90+45*\i)}) {$\lab$};}
  \foreach \i in {0,...,7} {
    \pgfmathtruncatemacro{\j}{mod(\i+5,8)}
    \draw[cyc] (Q\i) to[bend left=12] (Q\j);}
  \node[font=\small,align=center] at (0,-0.15)
    {corner walk\\[1pt] $j \mapsto j+5 \pmod 8$};
  \node at (0,-3.35) {(b) one vertex cycle of length eight};
\end{scope}
\end{tikzpicture}
\caption{The genus-two computation. (a) The regular hyperbolic octagon with
interior angles $\pi/4$ and its side pairing: each side is carried onto the
opposite one by a hyperbolic translation of length
$2\,\mathrm{arccosh}(1+\sqrt2)$, and the four translations generate $\Ga$.
(b) The corner walk of Section~\ref{ssec:hyp}. Since $\gcd(5,8) = 1$ the
walk $j \mapsto j+5$ visits all eight corners in one cycle, their angles sum
to $8 \cdot \pi/4 = 2\pi$ as the Poincar\'e polygon theorem requires
\cite[Ch.~13]{Ratcliffe19}, and the product of the pairings along the cycle
is the identity of $O^+(2,1)$, which is checked numerically to
$3.4\times10^{-11}$. The quotient is a closed orientable two-manifold of
genus two, that is a sphere with two handles, with $\chi = -2$ and
hyperbolic area $-2\pi\chi = 4\pi$.}
\label{fig:octpair}
\end{figure}
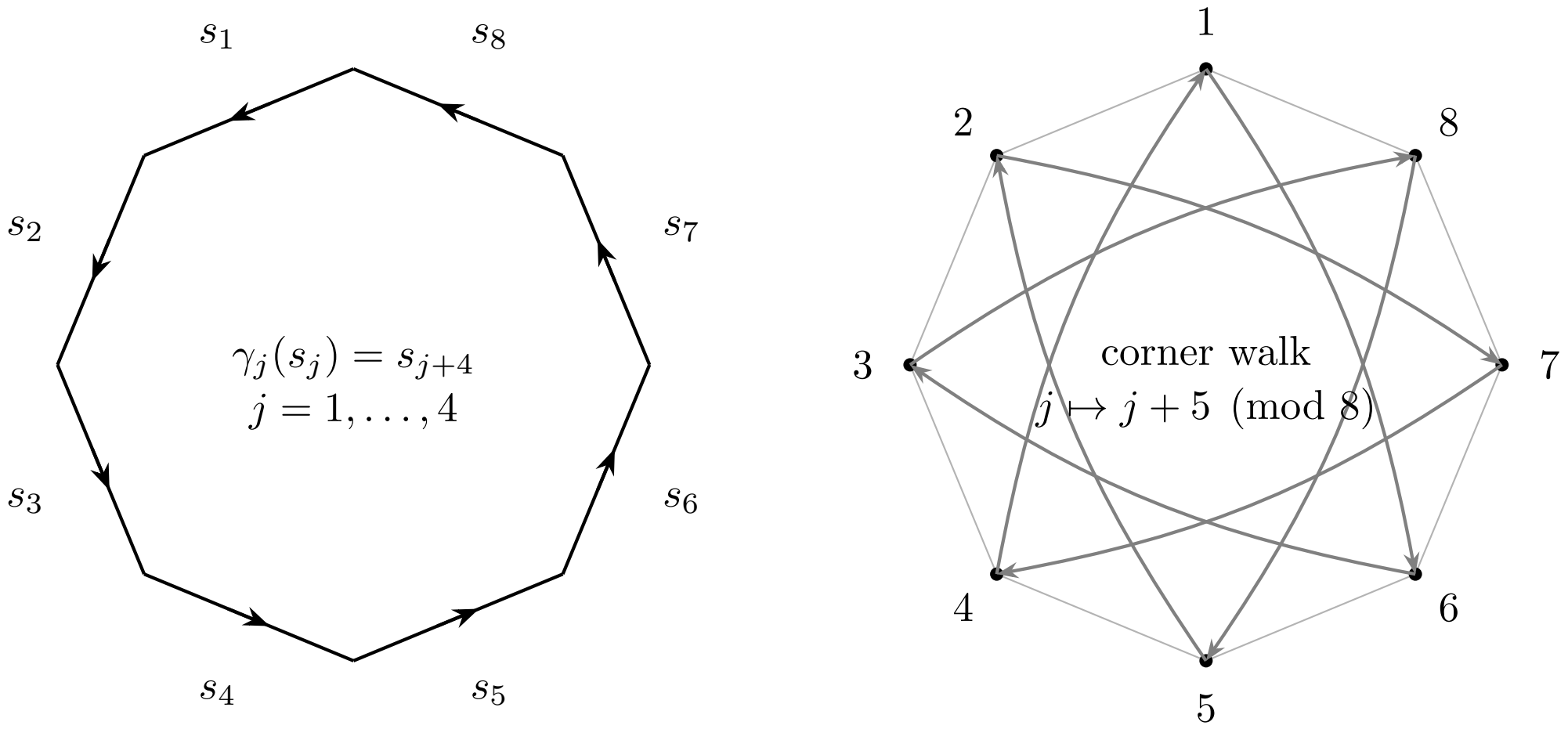

The corner cycle is computed by a walk: from a corner, cross the side to
its right by the pairing, turn to the next side, and repeat until the
starting corner returns; the composite of the pairings along the walk must
be the identity of $O^+(2,1)$. Two conventions matter, the order of
composition, which symmetry hides on the octagon and Klein's pairing
exposes by ten orders of magnitude, and a direction flag once
orientation-reversing pairings are admitted; both are
caught by the checks of Section~\ref{ssec:gb}.

\subsection{Meshes that respect the identifications}\label{ssec:mesh}

\begin{figure}[htbp]
\centering
\begin{minipage}[t]{0.31\textwidth}\centering\includegraphics[width=\linewidth]{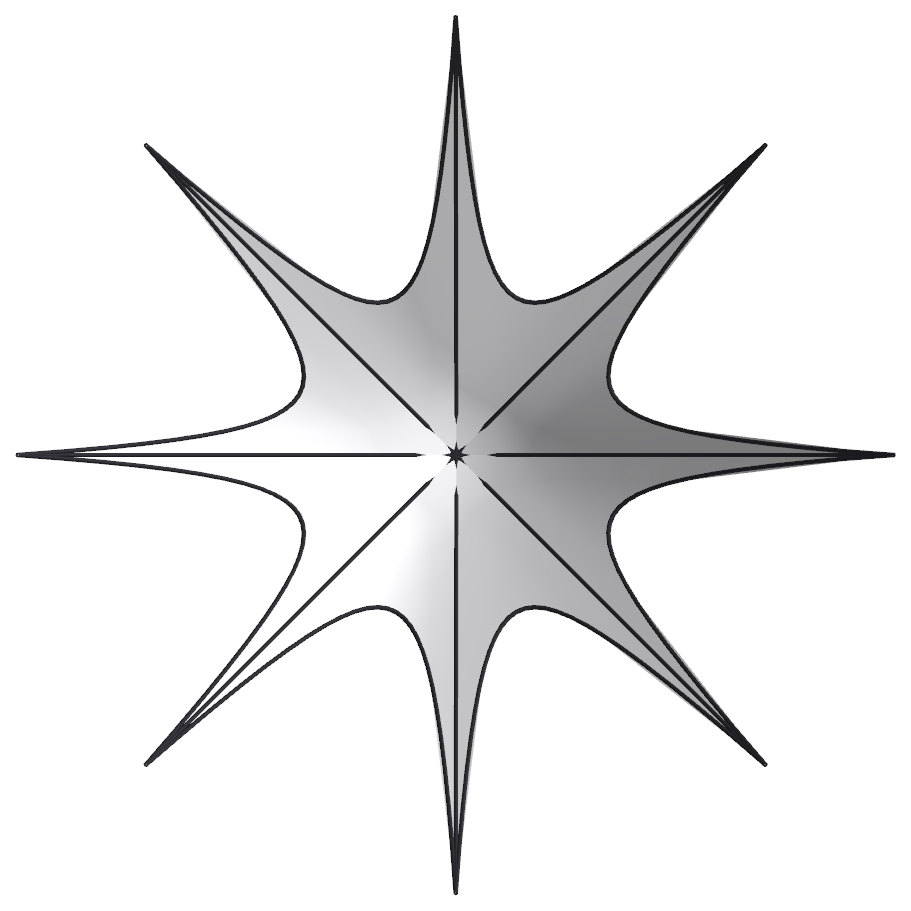}\\[2pt]{\small level $0$: $8$ triangles}\end{minipage}\hfill
\begin{minipage}[t]{0.31\textwidth}\centering\includegraphics[width=\linewidth]{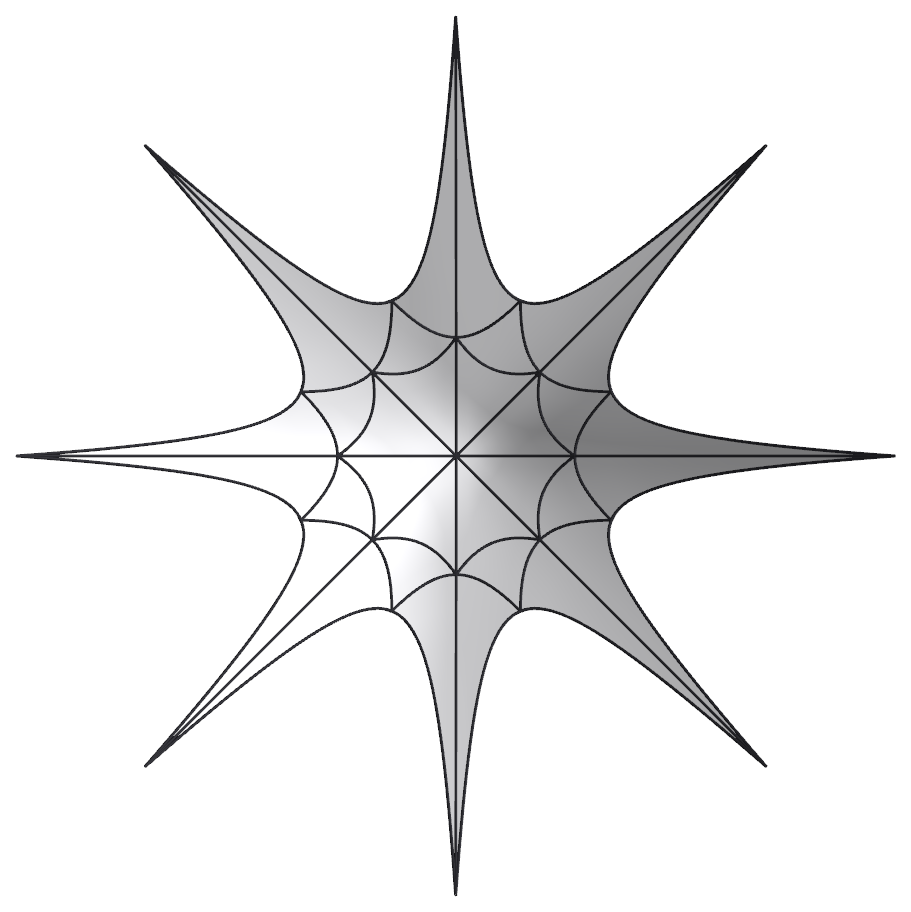}\\[2pt]{\small level $1$: $32$ triangles}\end{minipage}\hfill
\begin{minipage}[t]{0.31\textwidth}\centering\includegraphics[width=\linewidth]{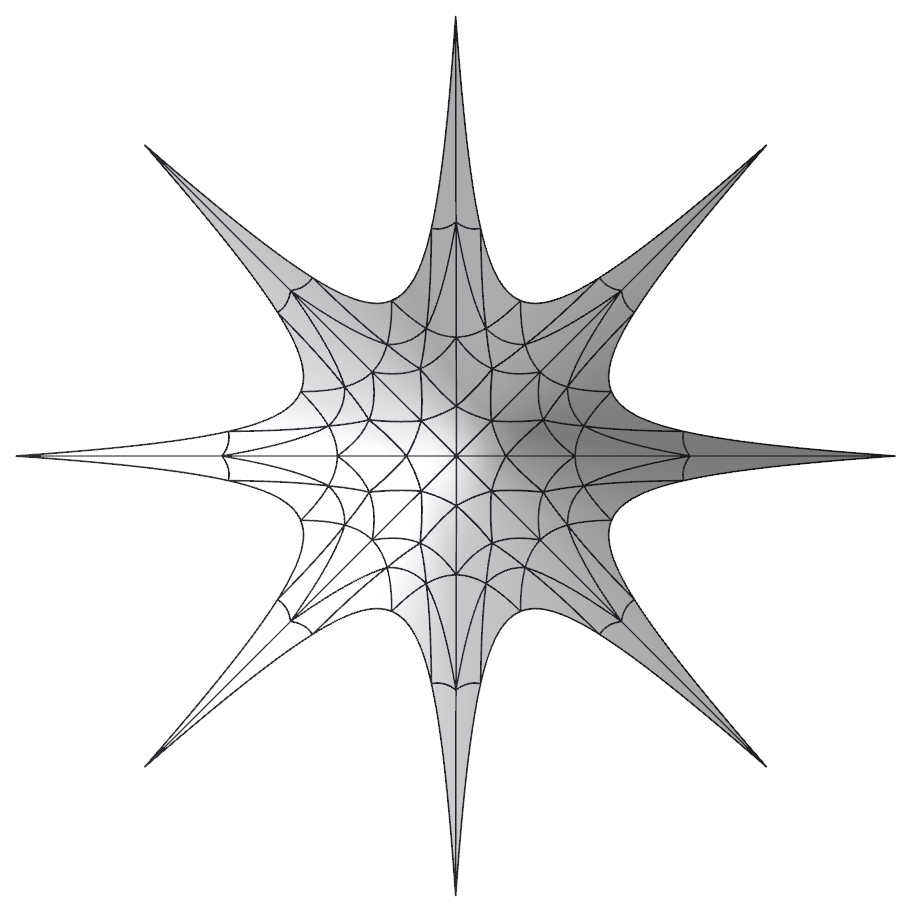}\\[2pt]{\small level $2$: $128$ triangles}\end{minipage}
\caption{Pairing-compatible geodesic refinement of the Bolza octagon at
three levels. Every drawn curve is a geodesic of the surface and the
boundary subdivisions correspond under the side pairings.}
\label{fig:mesh}
\end{figure}

A triangulation $\tri$ of $F$ is pairing compatible if paired sides carry
matching subdivisions under their pairings. The $\Ga$-translates of $\tri$
then triangulate $X$, and the domain points on paired sides correspond
under the pairings. On the plane the structured triangulations of a rectangle are
compatible with the translations, and the symmetric ones with the glide
reflections. On the hyperboloid, refinement by joining geodesic midpoints
preserves compatibility, because isometries preserve geodesics and
midpoints, so the domain and its identifications are represented without approximation at every level
(Figure~\ref{fig:mesh}); no polygonal approximation of the surface is ever
introduced, in either model.

\subsection{Other fundamental domains}\label{ssec:otherdomains}

\begin{figure}[htbp]
\centering
\begin{minipage}[t]{0.31\textwidth}\centering\includegraphics[width=\linewidth]{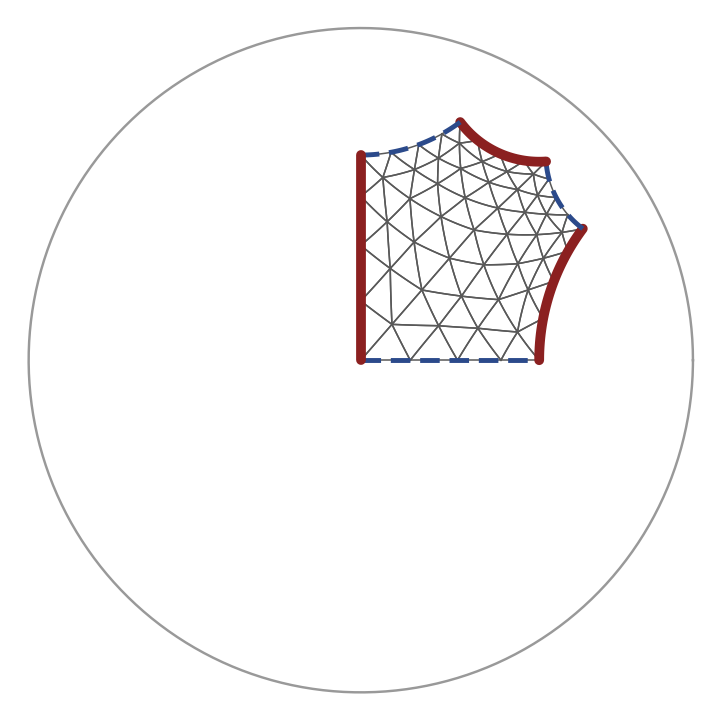}\\[2pt]{\small a right-angled hexagon, alternate sides $a = b = c = 1.2$, fan mesh refined twice}\end{minipage}\hfill
\begin{minipage}[t]{0.31\textwidth}\centering\includegraphics[width=\linewidth]{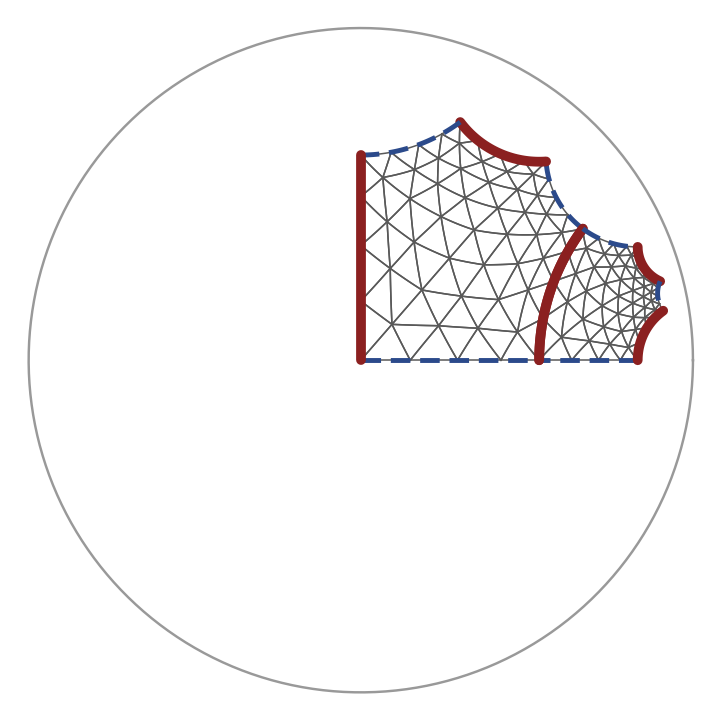}\\[2pt]{\small a pair of pants: the hexagon and its reflection across a seam}\end{minipage}\hfill
\begin{minipage}[t]{0.31\textwidth}\centering\includegraphics[width=\linewidth]{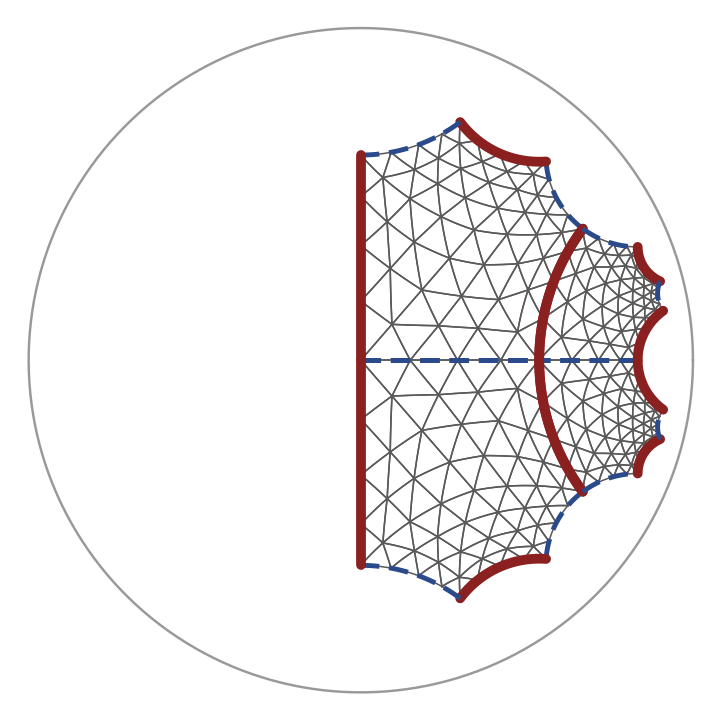}\\[2pt]{\small four hexagons around a vertex: a genus-two fundamental domain}\end{minipage}
\caption{The pants decomposition in the Poincar\'e disk. Seams, along
which the two hexagons of a pair of pants are glued, are drawn as thick
solid lines (dark red); the halves of the boundary geodesics, along which
pairs of pants are glued to each other with a twist, are drawn as thinner
dashed lines (blue), so the two kinds of side remain distinct in black and
white. All interior angles are
$\pi/2$; the hexagon closes under its six right-angle turns to
$6\times10^{-13}$.}
\label{fig:pants}
\end{figure}

The input to the construction below is a triangulation of the quotient
together with an isometry across each interior edge, and a side-paired
polygon is one way to supply it, with the isometries being deck
transformations of the polygon's sides. It is not the only way. A closed
hyperbolic surface of genus $g \ge 2$ decomposes along $3g - 3$ disjoint
simple closed geodesics into $2g - 2$ pairs of pants, and each pair of
pants into two isometric right-angled hexagons \cite[Ch.~3]{Buser92}; the
surface is then $4g - 4$ hexagons glued along their sides by isometries,
and the gluing is described by the $6g - 6$ Fenchel--Nielsen coordinates,
the lengths of the $3g-3$ geodesics and the twists along them. A right-angled hexagon is determined by three alternate side lengths,
half the boundary lengths of its pair of pants, and Figure~\ref{fig:pants}
shows one hexagon, a pair of pants and four hexagons around a common
vertex, a fundamental domain of a genus-two surface. Every interior angle
is $\pi/2$ at every genus, each piece sits near the origin of its own
chart, and the conformal class is an explicit input; these are the three
properties the regular $4g$-gon lacks at large genus
(Section~\ref{ssec:num-ladder}). Only the mesh layer
changes: the rows of Section~\ref{ssec:rows} are written across each glued
side against the neighbor transported by the gluing isometry, in the same way as
across a paired side of a polygon.

That the polygon and the group are inessential is tested.
Table~\ref{tab:intrinsic} presents the Bolza surface from its combinatorial
triangulation and hyperbolic edge lengths alone: each triangle is placed in
$\HH$ from its three edge lengths, the isometry across each interior edge is
computed from the two placements, and assembly proceeds as in
Section~\ref{sec:discrete}. The transitions carry shared vertices across
to $6\times10^{-14}$, the area is $4\pi$ to $10^{-14}$, and $\mu_1$
agrees with the octagon computation of Table~\ref{tab:bolza} to all digits
at every degree and level. The same layer accepts the edge lengths of a
pants decomposition, which is how a surface given by Fenchel--Nielsen
coordinates or by a discrete uniformization enters; the hexagon
presentation of Figure~\ref{fig:pants} is stated here as the input format
for that companion computation and is not run through the eigenvalue
pipeline in this paper.

\begin{table}[htbp]
\centering
\caption{The Bolza surface presented as an intrinsic triangulation:
faces, shared edges and hyperbolic edge lengths only, with no fundamental
polygon and no group. Each triangle is placed in $\HH$ separately and the
transition isometry across each edge is computed from the two placements;
the residual column is the largest mismatch of a shared vertex under its
transition. The eigenvalues coincide with the octagon computation of
Table~\ref{tab:bolza} to the digits shown.}
\label{tab:intrinsic}
\footnotesize
\begin{tabular}{rrrllll}
\toprule
level & $d$ & $\dim S^0_d$ & transition residual & area defect & $\mu_{0,h}$ & $\mu_1$ (rel.\ error) \\
\midrule
1 & 4 & 254 & $8.9\times10^{-14}$ & $3.6\times10^{-14}$ & $7.8\times10^{-15}$ & 3.852134233 ($3.5\times10^{-3}$) \\
1 & 6 & 574 & $8.9\times10^{-14}$ & $3.4\times10^{-14}$ & $1.6\times10^{-14}$ & 3.839143822 ($6.7\times10^{-5}$) \\
2 & 4 & 1022 & $6.1\times10^{-14}$ & $3.6\times10^{-15}$ & $9.5\times10^{-15}$ & 3.838936644 ($1.3\times10^{-5}$) \\
2 & 6 & 2302 & $6.1\times10^{-14}$ & $7.1\times10^{-15}$ & $2.1\times10^{-14}$ & 3.838887323 ($1.7\times10^{-8}$) \\
\bottomrule
\end{tabular}
\end{table}

\subsection{The identifications as rows of the smoothness matrix}\label{ssec:rows}

The single fact that makes the quotient computation identical in form to
the computation on a domain is the following.

\begin{proposition}[Pairings act trivially on coefficients]\label{prop:coeff}
Let $T \subset X_\kappa$ be a geodesic triangle with vertex matrix $V$ and
$\gamma$ an isometry of $X_\kappa$, acting linearly on $\R^3$. Then the
barycentric coordinates of $\gamma x$ with respect to $\gamma T$ are those
of $x$ with respect to $T$, and if $s|_T = \sum_\alpha c_\alpha
B^d_\alpha(\,\cdot\,; T)$ then $(s \circ \gamma^{-1})|_{\gamma T} =
\sum_\alpha c_\alpha B^d_\alpha(\,\cdot\,; \gamma T)$.
\end{proposition}

\begin{proof}
$Vb = x$ implies $(\gamma V) b = \gamma x$, and $\gamma V$ is the vertex
matrix of $\gamma T$.
\end{proof}

A side pairing therefore carries a triangle's coefficient vector unchanged
to the image triangle. Across a paired edge the $C^r$ conditions
\eqref{eq:Cr} are imposed in the same way as across an interior edge, with the
neighboring triangle first transported by the pairing, so that the fourth
vertex entering \eqref{eq:Cr} is $\gamma_s v_4$ and the B-coefficients
of $\widetilde T$ are used unchanged, by Proposition~\ref{prop:coeff}. This is the whole topological content
of the discretization.

\begin{theorem}[Quotient splines]\label{thm:quotient}
Coefficient arrays on the triangles of a pairing-compatible triangulation
$\tri$ of $F$ that satisfy \eqref{eq:Cr} across interior edges and across
each paired edge after transport by its pairing are in one-to-one
correspondence with $\Ga$-invariant $C^r$ splines on the lifted
triangulation of $\Omega$, the $\Ga$-invariant region of $X$ covered by the
images of $F$, hence with $C^r$ splines on the quotient $\Omega/\Ga$; for a
closed surface $\Omega = X$, and for the M\"obius band $\Omega$ is the
strip $\R\times[0,b]$. The statement holds whether or not $\Ga$ contains
orientation-reversing isometries.
\end{theorem}

\begin{proof}
Transport every coefficient vector to all $\Ga$-images of its triangle by
Proposition~\ref{prop:coeff}; different group words reaching the same
triangle give the same geometric triangle and the same coefficients because
the pairings present a genuine quotient. Interior edges of every copy
satisfy \eqref{eq:Cr}, and paired edges do so by hypothesis, so the lifted
function is $C^r$ and $\Ga$-invariant. Conversely the restriction of a
quotient spline to $F$ satisfies both families. Linearity of the isometries
is all that is used, so orientation plays no role.
\end{proof}

In matrix terms the smoothness matrix of the quotient is the interior
matrix with the paired-edge rows appended, its kernel is the quotient
spline space $S^r_d(X/\Ga, \tri)$, and the null-space matrix $Z$ is built
from it in the same way as on a domain. Two features of the rows are worth
recording. The pairing never enters a matrix entry: on the Bolza octagon at
degree four the barycentric coordinates of the transported fourth vertex
are $(-1, 1, 1)$, the same numbers as for a flat fold, although the pairing
isometry has Frobenius norm $21.3$, because the neighbor is transported
before those coordinates are computed. And the rows around an identified vertex are dependent,
two per vertex cycle on a closed surface, which is where the topology shows
in the rank.

\begin{proposition}[Dimension of the quotient spaces]\label{prop:dim}
Let $\tri$ be a pairing-compatible triangulation of $F$ with $V$, $E$, $T$
vertices, edges and triangles counted on the quotient, so that
$V - E + T = \chi$. Then
\begin{equation}\label{eq:dim0}
  \dim S^0_d = V + (d-1) E + \binom{d-1}{2} T, \qquad
  \rank J^{(0)} = N - \dim S^0_d ,
\end{equation}
and, for $d \ge 5$,
\begin{equation}\label{eq:dim1}
  \dim S^1_d = \binom{d-1}{2} T + 3\chi + \sigma ,
\end{equation}
where $\sigma$ is the number of singular vertices, those at which the
edges lie on two lines, each of which adds one dimension.
\end{proposition}

\begin{proof}
For $r = 0$ the space consists of the continuous piecewise elements, and a
continuous piecewise polynomial is determined by its values at the domain
points of the quotient triangulation, each counted once; the count of
distinct domain points is $V$ vertices, $d-1$ interior points on each edge
and $\binom{d-1}{2}$ interior points on each triangle, which is
\eqref{eq:dim0}. The identification enters only through the fact that $V$
and $E$ are counted on the quotient, that is, cycles of identified vertices
and pairs of identified edges count once.

For $r = 1$ and $d \ge 5$ the generic dimension of a planar $C^1$ space is
known \cite[Ch.~9]{LaiSchumaker07}, and the local nature of the smoothness
conditions makes the count on a quotient the same computation as on a
simply connected patch, with the Euler relation of the quotient in place of
the planar one. Writing the total number of coefficients as
$\binom{d+2}{2}T$, the number of $C^1$ rows as $(2d+1)E$ and the
dependencies as three per vertex cycle, plus one more at each singular
vertex, one at which all edges lie on two straight lines, and
using $V - E + T = \chi$ and $3T = 2E - E_\partial$ gives \eqref{eq:dim1}
after simplification, with the boundary term of the corollary below. The
identity is a statement about the generic rank of the constraint system,
so we treat it as a prediction and compare it with the computed rank in
Table~\ref{tab:dim} rather than assuming it.
\end{proof}

\begin{corollary}[Surfaces with boundary]\label{cor:dimb}
If the quotient has a boundary consisting of $E_\partial$ edges, the
dimension formula \eqref{eq:dim1} acquires the term $(d-1)E_\partial$, the
boundary edges carrying no smoothness condition.
\end{corollary}

On the criss-cross mesh of the square with $n \times n$ cells, every cell
center is a vertex at which the four edges lie on two straight lines, that
is, a singular vertex in the sense of Morgan and Scott \cite{MorganScott75},
\cite[Ch.~9]{LaiSchumaker07}, so $\sigma = n^2$;
this is the reason the criss-cross mesh is used here, since it makes the
$C^1$ space larger and the comparison with the identity sharper. The
M\"obius band has $E_\partial = 2n$ boundary edges. Table~\ref{tab:dim}
compares the computed dimension $N - \rank J$ with the prediction on all
three flat quotients and on the two hyperbolic ones. The identity holds at
every configuration with $n \ge 4$; at $n = 2$ the mesh is too coarse for
the generic count, a single cell then having two of its sides identified
with each other, and the computed dimension is larger, which is the
expected behavior of dimension formulas on degenerate configurations and
is reported rather than hidden.

\begin{table}[htbp]
\centering
\caption{Dimension of the quotient spline spaces: the computed value
$N - \rank J$ from the rank-revealing elimination against the prediction of
Proposition~\ref{prop:dim} and Corollary~\ref{cor:dimb}. Flat quotients on
the criss-cross mesh of the square with $n\times n$ cells, so $T = 4n^2$,
$\sigma = n^2$ and, for the M\"obius band, $E_\partial = 2n$; hyperbolic
quotients on the geodesic mesh at level $L$, where $\sigma = 0$. The
$C^0$ prediction is \eqref{eq:dim0} with the counts taken on the quotient.}
\label{tab:dim}
\small
\begin{tabular}{llcccrrl}
\toprule
surface & mesh & $d$ & $r$ & $\chi$ & computed & predicted & prediction \\
\midrule
torus & $n=4$ & 2 & 0 & 0 & 128 & 128 & $32 + 96 + 0$ \\
 & $n=8$ & 4 & 0 & 0 & 2048 & 2048 & $128 + 3\cdot384 + 3\cdot256$ \\
 & $n=4$ & 6 & 1 & 0 & 656 & 656 & $10\cdot64 + 0 + 16$ \\
 & $n=8$ & 6 & 1 & 0 & 2624 & 2624 & $10\cdot256 + 0 + 64$ \\
Klein bottle & $n=4$ & 2 & 0 & 0 & 128 & 128 & as the torus \\
 & $n=4$ & 6 & 1 & 0 & 656 & 656 & $10\cdot64 + 0 + 16$ \\
 & $n=8$ & 6 & 1 & 0 & 2624 & 2624 & $10\cdot256 + 0 + 64$ \\
M\"obius band & $n=4$ & 4 & 0 & 0 & 528 & 528 & domain points \\
 & $n=4$ & 6 & 1 & 0 & 696 & 696 & $10\cdot64 + 16 + 5\cdot8$ \\
 & $n=8$ & 6 & 1 & 0 & 2704 & 2704 & $10\cdot256 + 64 + 5\cdot16$ \\
Bolza & $L=1$ & 4 & 0 & $-2$ & 574 & 574 & $14 + 3\cdot48 + 3\cdot32$ \\
 & $L=1$ & 6 & 1 & $-2$ & 314 & 314 & $10\cdot32 - 6$ \\
 & $L=2$ & 6 & 1 & $-2$ & 1274 & 1274 & $10\cdot128 - 6$ \\
$N_3$ & $L=1$ & 6 & 1 & $-1$ & 237 & 237 & $10\cdot24 - 3$ \\
\bottomrule
\end{tabular}
\end{table}

\subsection{The Gauss--Bonnet checks}\label{ssec:gb}

The Gauss--Bonnet theorem, $\int_M K\,dA = 2\pi\chi(M)$, touches every
layer of the construction and is applied in the model metric, before any
conformal factor enters, at three levels.

\emph{Combinatorial.} On the quotient triangulation $V - E + T = \chi$,
with $V$ counting vertex cycles of the polygon rather than its corners.
This tests the identification bookkeeping alone.

\emph{Angles.} For a geodesic triangulation of $F$ in the hyperbolic
metric, $\sum_T (\pi - \alpha_T - \beta_T - \gamma_T) =
\operatorname{Area}(F) = -2\pi\chi$, and at every vertex cycle the angles
sum to $2\pi$. The first tests the side pairings and the second the group
parameters: with wrong parameters the pairings still close combinatorially
but a vertex cycle has the wrong angle sum. On the flat quotients both
sums are identities of the plane, and the check reduces to the closing of
the vertex cycles.

\emph{Reference curvature by quadrature.} $\int_F K_X\,dA_X = 2\pi\chi$
with the assembly quadrature and the area density of the model, which
tests the quadrature against the closed-form angle result.

Table~\ref{tab:gb} reports the three rungs for the five quotients of this
paper. On the flat quotients $K_X = 0$, so the curvature integral is zero as
$2\pi\chi = 0$ requires, and the second and third rungs reduce to the
closing of the vertex cycles: all four
corners of the square form one cycle of angle sum $2\pi$ on the torus and
the Klein bottle, and two boundary vertices of angle $\pi$ on the M\"obius
strip. On the Bolza octagon the eight corners form one cycle with angle sum
$2\pi$, the area by angle defect is $4\pi$ to $2\times10^{-14}$, and the
Klein-chart quadrature of the hyperbolic area density converges to it,
$3.6\times10^{-2}$, $4.8\times10^{-4}$, $1.4\times10^{-7}$ and
$4.5\times10^{-11}$ at $8$, $16$, $32$ and $48$ points per direction, the
steep density $(1-\abs{y}^2)^{-3/2}$ near the polygon boundary being the
reason a high-order rule is needed on the coarse triangles.
The two remaining rungs, the flux identity for a spline conformal factor
and the curvature of an embedded spline surface, need a metric and are
stated in Section~\ref{sec:geometry}.

\begin{table}[htbp]
\centering
\caption{Metric-free Gauss--Bonnet checks in the model metric $g_X$. $V$,
$E$, $F$ are counted on the quotient; the angle column gives the angle sum
of each corner cycle of the polygon; the curvature column is
$\int_F K_X\,dA_X$, which Gauss--Bonnet requires to equal $2\pi\chi$ and
which vanishes on the flat quotients because $K_X = 0$ there; the last
column is the area of $F$ in $g_X$, equal to $-2\pi\chi$ on the hyperbolic
quotients since $K_X = -1$, and to $ab = 1$ for the unit square. For the
hyperbolic quotients the area is given by angle defect and by Klein-chart
quadrature at $48$ points per direction, the two defects in parentheses.}
\label{tab:gb}
\footnotesize
\setlength{\tabcolsep}{3pt}
\begin{tabular}{llrrrrlll}
\toprule
surface & polygon & $V$ & $E$ & $T$ & $\chi$ & corner cycles & $\int_F K_X\,dA_X$ & area of $F$ \\
\midrule
torus & square, $4\times4$ & 32 & 96 & 64 & 0 & one, $2\pi$ & $0$ & $1$ \\
Klein bottle & square, $4\times4$ & 32 & 96 & 64 & 0 & one, $2\pi$ & $0$ & $1$ \\
M\"obius band & square, $4\times4$ & 36 & 100 & 64 & 0 & two boundary, $\pi$ each & $0$ & $1$ \\
Bolza & octagon, $L=1$ & 14 & 48 & 32 & $-2$ & one, $2\pi$ & $-4\pi$ & $4\pi$ ($10^{-14}$, $10^{-11}$) \\
$N_3$ & hexagon $aabbcc$ & 2 & 3 & 1 & $-1$ & two, $2\pi$ each & $-2\pi$ & $2\pi$ ($10^{-15}$) \\
\bottomrule
\end{tabular}
\end{table}

\subsection{A first result: the closed-form spectra of the genus-one quotients}\label{ssec:flatspectra}

The flat quotients have closed-form spectra, so with the model metric alone
the discrete eigenvalue problem $a(u_h,v_h) = \mu_h\,b(u_h,v_h)$ on
$S^r_d(X/\Ga,\tri)$ tests the topological layer with no geometry in it. On
the unit-square torus the eigenvalues are $4\pi^2(m^2+n^2)$; on the Klein
bottle of \eqref{eq:flatpair} with $a = b = 1$ they are $4\pi^2 m^2 + \pi^2
n^2$ with $n$ even for the cosine modes in $x_1$ and $n$ odd for the sine
modes; on the M\"obius band with free sides they are $\pi^2(m^2+n^2)$ with
$m+n$ even. At $d = 4$ and at $(d,r) = (6,1)$ on the criss-cross mesh the
computed eigenvalues reproduce these to all printed digits, with their
multiplicities: $4\pi^2$ four times and $8\pi^2$ four times on the torus,
$4\pi^2$ three times and $5\pi^2$ twice on the Klein bottle, $2\pi^2$ twice
and $4\pi^2$ three times on the M\"obius band; at $d = 2$ the same
multiplicities appear with errors of $2\times10^{-4}$, the approximation
error of eigenfunctions that are not polynomials. The multiplicity three
of $4\pi^2$ on the Klein bottle, against four on the torus, is the glide
reflection acting on the spectrum, and it is the first place the paired
rows across an orientation-reversing pairing are seen to be right.

\section{Geometry: the conformal factor as data}\label{sec:geometry}

This section is short by design. The geometry of the surface enters the
computation as one positive function on the polygon, and the only
properties of it that the discretization and the analysis use are the two
identities of Lemma~\ref{lem:transplant} and the bounds $w_{\min}$,
$w_{\max}$, $\norm{w}_{C^1}$ of Corollary~\ref{cor:rates}.

Everything in Section~\ref{sec:topology} was done in the model metric
$g_X$. The surface $M$ of \eqref{eq:M} carries $\bar g = e^{2\lambda}g_X$
with $\lambda$ a $\Ga$-invariant smooth function, that is, a function on
the polygon $F$ whose values and derivatives match across paired sides; any
element of the spline space of Section~\ref{ssec:rows} has this property,
which is how prescribed factors are represented below. We write $w =
e^{2\lambda}$.

\subsection{Mass and energy of the conformal metric}

The area element, gradient and Laplace--Beltrami operator of $\bar g$ are
\begin{equation}\label{eq:conformal}
  dA_M = e^{2\lambda}\,dA_X, \qquad
  \nabla_M u = e^{-2\lambda}\nabla_X u, \qquad
  \Delta_M u = e^{-2\lambda}\Delta_X u ,
\end{equation}
the last the conformal transformation law in dimension two
\cite[Ch.~2]{Jost06}. Write $\ip{\xi}{\eta}_X$ for the inner product of two
tangent vectors in the model metric: the Euclidean dot product on the
plane, and the restriction of $\ip{\xi}{\eta}_{-1}$ to the tangent plane
on the hyperboloid, where it is positive definite; $\ip{\xi}{\eta}_M$
denotes the inner product of $\bar g = e^{2\lambda}g_X$. On the polygon define
\begin{equation}\label{eq:forms}
  a(u,v) := \int_F \ip{\nabla_X u}{\nabla_X v}_X \dA_X, \qquad
  b_w(u,v) := \int_F w\,u\,v \dA_X ,
\end{equation}
for $\Ga$-invariant $u, v$; both are integrals over the quotient since $F$
is a fundamental domain. The gradient $\nabla_X u$ and the inner product
$\ip{\cdot}{\cdot}_X$ both belong to the model, so $a$ is the Dirichlet form of $X$ and
contains no $\lambda$.

\begin{lemma}[Mass and energy]\label{lem:transplant}
For all $u, v \in W^{1,2}(M)$,
\begin{equation}\label{eq:ids}
  \int_M u\,v\,dA_M = b_w(u,v), \qquad
  \int_M \ip{\nabla_M u}{\nabla_M v}_M\,dA_M = a(u,v),
\end{equation}
and $E^{-1}\norm{u}_{L^2(X/\Ga)} \le \norm{u}_{L^2(M)} \le E\norm{u}_{L^2(X/\Ga)}$
with $E = e^{\max_F\abs{\lambda}}$; in particular $W^{1,2}(M) = W^{1,2}(X/\Ga)$
with equivalent norms.
\end{lemma}

\begin{proof}
The first identity is the first of \eqref{eq:conformal}. For the second,
which is where the dimension enters, since the two powers of $e^{2\lambda}$
cancel only when the domain is two-dimensional,
$\ip{\nabla_M u}{\nabla_M v}_M$ equals $e^{-2\lambda}\ip{\nabla_X u}{\nabla_X v}_X$
pointwise by the second, and the factor cancels against
$dA_M$. The norm
comparison is $E^{-2} \le w \le E^2$.
\end{proof}

The energy is therefore assembled in the model metric once, and the
surface enters the computation only through $w$ at the quadrature points.
On the flat quotients the model energy is the flat Dirichlet integral over
the square. On a hyperbolic quotient the same cancellation is applied a
second time: in the Klein chart $y = (x_1/x_0, x_2/x_0)$ of the hyperboloid
the polygon becomes a Euclidean polygon with straight sides, the hyperbolic
metric is $\rho(y)^2$ times a flat metric only in the Poincar\'e chart, but
the Dirichlet energy is chart independent, so
\begin{equation}\label{eq:hypenergy}
  a(u,v) = \int_{F_P} \nabla u\cdot\nabla v\,dy, \qquad
  b_w(u,v) = \int_{F_P} w\,\Bigl(\frac{2}{1-\abs{y}^2}\Bigr)^{2} u\,v\,dy
\end{equation}
in the Poincar\'e chart $F_P$, and the hyperbolic area density joins $w$ in
the weight. In the implementation the integrals are evaluated on the
hyperboloid through the Klein chart, where geodesic triangles are Euclidean
triangles, with the tangential gradient of Section~\ref{ssec:lap}; the
statement \eqref{eq:hypenergy} is what makes the hyperbolic stiffness matrix
a flat matrix in disguise and is the reason the same solver serves all
genera.

\subsection{Normalizations}

On a hyperbolic quotient the group $\Ga$ fixes the conformal structure, so
there is no M\"obius freedom in $\lambda$; the only normalization is the
scale, and we do not impose one, the hyperbolic area $-2\pi\chi$ of the
model serving as the reference. On the torus the conformal structure is
fixed by the modulus of the defining parallelogram, the complex number
$\tau$ whose ratio of sides it records, two flat tori being conformally
equivalent if and only if their moduli agree; here the parallelogram is the
unit square and $\tau = i$, and
$\lambda$ is determined up to an additive constant which we fix by
$\int_F w\dA_X = \operatorname{Area}(F)$ in the experiments that compare
spectra. On the Klein bottle and the M\"obius strip the same holds with the
glide.

\subsection{Instances}\label{ssec:instances}

\emph{A prescribed factor.} Any $\Ga$-invariant smooth $\lambda$ defines
an instance; the experiments use $\lambda = 0.3\cos 2\pi x_1 + 0.2\sin
2\pi x_2$ on the torus, $\lambda = 0.3\cos 2\pi x_1\cos 2\pi x_2$ on the
Klein bottle, which is invariant under the glide $(x_1, x_2) \mapsto
(1-x_1, x_2+1)$, and a spline $\lambda$ on the Bolza surface.

\emph{An embedded torus of revolution.} Let $\Sigma \subset \R^3$ be the
torus with radii $R > r > 0$, parametrized by
$(\theta, \phi) \mapsto ((R + r\cos\theta)\cos\phi,\,
(R + r\cos\theta)\sin\phi,\, r\sin\theta)$, whose induced metric is
$r^2 d\theta^2 + (R + r\cos\theta)^2 d\phi^2$. Introducing the meridian
variable
\begin{equation}\label{eq:torusconf}
  u(\theta) = \int_0^\theta \frac{r\,dt}{R + r\cos t}
  = \frac{2r}{\sqrt{R^2-r^2}}\,
    \arctan\Bigl(\sqrt{\tfrac{R-r}{R+r}}\,\tan\tfrac{\theta}{2}\Bigr),
    \qquad 0 \le \theta < \pi,
\end{equation}
extended to $[0, 2\pi)$ by $u(\theta) = U - u(2\pi-\theta)$, the continuous
branch of the integral, makes the metric $(R + r\cos\theta)^2(du^2 + d\phi^2)$, so $\Sigma$ is the
flat torus $[0, U] \times [0, 2\pi]$ with $U = u(2\pi) = 2\pi r/\sqrt{R^2 -
r^2}$, carrying the conformal factor
\begin{equation}\label{eq:torusw}
  w(u, \phi) = \bigl(R + r\cos\theta(u)\bigr)^2 ,
\end{equation}
where $\theta(u)$ inverts \eqref{eq:torusconf} in closed form. The
conformal class of $\Sigma$ is that of the rectangle of modulus
$\tau = iU/2\pi = i\,r/\sqrt{R^2-r^2}$, and the Clifford torus is the case
$\tau = i$, that is $R = r\sqrt2$. The tori of Figure~\ref{fig:gallery} are drawn from
this data: the conformal factor \eqref{eq:torusw} is what enters the
computation, and the embedding is used only to display the surface.

\emph{A hyperbolic surface with a prescribed factor.} The Bolza surface
with $\lambda$ a spline of degree six and smoothness one on the quotient,
fixed at the coarsest level and carried to the finer meshes by midpoint
subdivision, so that the metric does not change with the mesh.

\emph{A surface given as a mesh.} The pair $(\Ga, \lambda)$ must then be
computed by discrete uniformization; that instance is the subject of a
companion paper.

\subsection{The remaining Gauss--Bonnet rungs}\label{ssec:gb2}

The curvature of $\bar g$ is $\bar K = e^{-2\lambda}(K_X - \Delta_X\lambda)$
with $K_X \in \{0, -1\}$, so
\begin{equation}\label{eq:gbflux}
  \int_M \bar K\,dA_M = K_X\operatorname{Area}(F)
  - \int_F \Delta_X\lambda\,dA_X ,
\end{equation}
so for a closed quotient Gauss--Bonnet reduces to
$\int_F \Delta_X\lambda\,dA_X = 0$, and for a quotient satisfying
Assumption~\ref{ass:boundary} the remaining flux is the boundary
geodesic-curvature term. The integral is not automatically zero for an
arbitrary function on the polygon, and this is what makes it a test.

\begin{proposition}[Flux identity]\label{prop:flux}
Let $\lambda \in S^1_d(X/\Ga, \tri)$. Then
\begin{equation}\label{eq:flux}
  \int_F \Delta_X \lambda \, dA_X
  = \sum_{T\in\tri} \int_{\partial T}
    \frac{\partial \lambda}{\partial n}\, ds
  = \int_{\partial M} \frac{\partial \lambda}{\partial n}\, ds_X ,
\end{equation}
which vanishes when $X/\Ga$ is closed, so that \eqref{eq:gbflux} reduces
to $\int_M \bar K\,dA_M = 2\pi\chi$ for every spline conformal factor of
smoothness at least one. Under Assumption~\ref{ass:boundary} the boundary
of $M$ has geodesic curvature $\bar k_g = e^{-\lambda}\,\partial\lambda/
\partial n$ in $\bar g$, so that $\int_{\partial M}\bar k_g\,ds_M =
\int_{\partial M}\partial\lambda/\partial n\,ds_X$ and \eqref{eq:gbflux}
becomes the Gauss--Bonnet identity with boundary,
$\int_M \bar K\,dA_M + \int_{\partial M}\bar k_g\,ds_M = 2\pi\chi$.
\end{proposition}

\begin{proof}
The first equality is the divergence theorem on each triangle, $\lambda$
being a polynomial there. In the sum, each interior edge appears twice with
opposite outward normals, and the two normal derivatives agree because
$\lambda$ is $C^1$ across it, so the contributions cancel. Each boundary
edge of $F$ appears once, but its partner appears once as well, and the
pairing is an isometry carrying the one edge to the other and reversing the
outward normal; since $\lambda$ is $\Ga$-invariant its normal derivative is
carried along, so those contributions cancel in pairs. The free edges, if
any, are what remains, and their union is $\partial M$.
\end{proof}

On a closed quotient the identity is a test of the paired rows alone. On
a quotient with boundary the free sides of $F$ contribute the flux
$\int_{\partial M}\partial\lambda/\partial n\,ds_X$, which is the geodesic
curvature term of the boundary in $\bar g$: the sides are geodesics of the
model but not of $\bar g$ unless $\partial\lambda/\partial n = 0$ on them,
the conformal change of geodesic curvature being $\bar k_g =
e^{-\lambda}(k_g + \partial\lambda/\partial n)$ with $k_g = 0$ here. The
check on the M\"obius band is therefore that the computed curvature
integral and the computed boundary flux sum to $2\pi\chi = 0$.

The identity holds in the continuum and up to quadrature error in
the computation, so its measured value tests the paired $C^1$ rows
themselves: it fails by a computable flux if a pairing is misoriented, if a
row across an identified edge is missing, or if the corner walk composes in
the wrong order, and each of those errors leaves the $C^0$ merging and the
dimension count intact.

\section{The discrete problems}\label{sec:discrete}

\subsection{Variational forms}\label{ssec:weak}

Let $f \in L^2(M)$ with $\int_M f\,dA_M = 0$. By Lemma~\ref{lem:transplant}
the weak form of the Poisson equation $-\Delta_M u = f$ with
$\int_M u\,dA_M = 0$ is the problem on the polygon in the model metric:
find $u \in W^{1,2}(X/\Ga)$ with $b_w(u,1) = 0$ such that
\begin{equation}\label{eq:poissonW}
  a(u,v) = b_w(f,v) \qquad \text{for all } v \in W^{1,2}(X/\Ga),
\end{equation}
and the eigenvalue problem $-\Delta_M u = \mu u$ is the pencil
\begin{equation}\label{eq:evpW}
  a(u,v) = \mu\, b_w(u,v) \qquad \text{for all } v \in W^{1,2}(X/\Ga).
\end{equation}
Both are well posed. The form $b_w$ is an inner product equivalent to the
$L^2$ inner product of the model by Lemma~\ref{lem:transplant}, and $a$ is
coercive on the closed subspace $\{v : b_w(v,1) = 0\}$ of the closed
quotient, since there $a(v,v) \ge \mu_1(M)\,b_w(v,v)$ with $\mu_1(M) > 0$
the first nonzero eigenvalue; the Lax--Milgram lemma
\cite[Ch.~2]{BrennerScott08} gives a unique solution of
\eqref{eq:poissonW}, which then holds for all $v$ because both sides vanish
at $v = 1$. The solution operator of \eqref{eq:evpW} is compact and
self-adjoint in $b_w$, so the spectrum is real and discrete,
$0 = \mu_0 < \mu_1 \le \mu_2 \le \cdots \to \infty$
\cite[Ch.~I]{Chavel84}. The quotients with boundary are admitted under
the following standing assumption, which the M\"obius band and the
cylinder satisfy.

\begin{assumption}[Quotients with boundary]\label{ass:boundary}
The free sides of $F$ form, on the quotient, finitely many closed curves
that are geodesics of the model metric $g_X$ without corners, and the
Laplace--Beltrami operator is taken with the natural boundary condition
$\partial u/\partial n = 0$ on $\partial M$, where $n$ is the outward
normal of $\bar g$.
\end{assumption}

Under Assumption~\ref{ass:boundary} the weak forms \eqref{eq:poissonW} and
\eqref{eq:evpW} are unchanged, since the natural condition imposes nothing
on the trial and test spaces, the constraint $b_w(u,1) = 0$ is kept for the
Poisson problem, and the spectrum is the Neumann spectrum of $M$; the
normal derivative is the same for $\bar g$ and $g_X$ up to the factor
$e^{-\lambda}$, so the condition is $\partial u/\partial n = 0$ in the model
as well. On the M\"obius band the single boundary circle is the image of
the two free sides $x_2 = 0, b$, joined by the glide into one closed
straight line of the plane, so the assumption holds; the cylinder has two
such circles. The statements above hold with the same proofs, elliptic
regularity for the Neumann problem on a compact manifold with smooth
boundary taking the place of regularity on a closed manifold
\cite[Ch.~5]{Taylor11}.

\subsection{The discrete problems in broken coefficients}\label{ssec:matrices}

Let $S_h = S^r_d(X/\Ga, \tri)$ be the space of Theorem~\ref{thm:quotient},
$N = \binom{d+2}{2}\abs{\tri}$ the number of broken coefficients, $J$ the
smoothness matrix with its interior and paired rows, and $Z$ with
$\range Z = \ker J$. On each triangle $T$, with the quadrature points
$x_q \in T$ and weights $\omega_q$ of Section~\ref{ssec:quad} and the
Bernstein basis \eqref{eq:bern}, the element matrices and vectors are
\begin{equation}\label{eq:elem}
\begin{aligned}
  (K_T)_{\alpha\beta} &= \sum_q \omega_q\,
     \ip{\nabla_X B^d_\alpha(x_q)}{\nabla_X B^d_\beta(x_q)}_X, &\qquad
  (M_{w,T})_{\alpha\beta} &= \sum_q \omega_q\, w(x_q)\,
     B^d_\alpha(x_q) B^d_\beta(x_q),\\
  (F_T)_\alpha &= \sum_q \omega_q\, w(x_q)\, f(x_q)\, B^d_\alpha(x_q), &
  (c_1)_\alpha &= \text{coefficients of } 1 ,
\end{aligned}
\end{equation}
and $K = \operatorname{diag}_T K_T$, $M_w = \operatorname{diag}_T M_{w,T}$
are block diagonal, one block per triangle, with $F$ and $c_1$ the
concatenations. Three features of \eqref{eq:elem} carry the paper. The
stiffness matrix $K$ contains no $w$, so it is assembled once per
$(\tri, d)$ and reused for every metric on that quotient. The topology is
not in $K$ or $M_w$ either, only in $J$; the broken matrices are the same
for the torus and the Klein bottle on the same mesh. And $c_1$ exists
if and only if the constants lie in the space: on the flat quotients at every
degree, on the hyperbolic ones for even $d$ only, by
Section~\ref{sec:bb}.

The discrete Poisson problem is: find $c \in \ker J$ with $c_1^\top M_w c = 0$
and $y^\top K c = y^\top F$ for all $y \in \ker J$. With $c = Z\hat c$ and a
scalar multiplier $\nu$ this is the bordered symmetric system
\begin{equation}\label{eq:bordered}
  \begin{bmatrix} Z^\top K Z & g\\ g^\top & 0\end{bmatrix}
  \begin{bmatrix}\hat c\\ \nu\end{bmatrix}
  = \begin{bmatrix} Z^\top F\\ 0\end{bmatrix},
  \qquad g = Z^\top M_w c_1 ,
\end{equation}
whose matrix is nonsingular because $Z^\top K Z$ is positive semidefinite
with kernel spanned by the reduced coefficients of the constant and
$g^\top \hat c_1 = \int_F w\,dA_X > 0$. The discrete eigenvalue problem is
the reduced pencil
\begin{equation}\label{eq:pencil}
  (Z^\top K Z)\,\hat c = \mu_h\,(Z^\top M_w Z)\,\hat c ,
\end{equation}
with $Z^\top M_w Z$ positive definite, solved by shift-invert Lanczos
\cite{LSY98} at a small negative shift, which maps the low end of the spectrum including
$\mu_0 = 0$ to dominant separated eigenvalues. The multiplier $\nu$ of
\eqref{eq:bordered} is the discrete compatibility defect and is reported as
a solver check; the residual of \eqref{eq:bordered} must be read after
projection by $Z^\top$, since the broken residual $Kc - F$ is a Lagrange
multiplier in $\range J^\top$ and is $O(1)$ even for the discrete
solution itself.

\subsection{Three structural facts}\label{ssec:exact}

The following hold for every $\tri$, $d$ and $r$, and are used as
checks throughout Section~\ref{sec:numerics}.

\begin{proposition}\label{prop:exactfacts}
Let $S_h \subset W^{1,2}(X/\Ga)$ and let $\mu_{i,h}$ be the eigenvalues of
\eqref{eq:pencil}.
\begin{enumerate}
\item[(i)] \emph{One-sidedness.} $\mu_{i,h} \ge \mu_i$ for
$i = 0, \ldots, \dim S_h - 1$.
\item[(ii)] \emph{Reproduced kernel.} If the constants lie in $S_h$ then
$(1, 0)$ is a discrete eigenpair, so $\mu_{0,h} = 0$.
\item[(iii)] \emph{Uniform weight perturbation.} If a positive function
$\widehat w$ is used in place of $w$ and
$\delta = \norm{\widehat w/w - 1}_{L^\infty} < 1$, that is
$(1-\delta)\,w \le \widehat w \le (1+\delta)\,w$ pointwise, so that
$(1-\delta)\,b_w \le b_{\widehat w} \le (1+\delta)\,b_w$, then the
eigenvalues $\widehat\mu_{i,h}$ of the pencil with mass form
$b_{\widehat w}$ satisfy
$\mu_{i,h}/(1+\delta) \le \widehat\mu_{i,h} \le \mu_{i,h}/(1-\delta)$
for every $i$.
\end{enumerate}
\end{proposition}

\begin{proof}
(i) is the Courant--Fischer principle \cite[Ch.~I]{Chavel84} applied over
subspaces of $S_h$; (ii) is $a(1, v_h) = 0 = \mu\,b_w(1, v_h)$; (iii)
follows from $(1-\delta)b_w \le b_{\widehat w} \le (1+\delta)b_w$ as
quadratic forms and the monotonicity of the Courant--Fischer minimum in the
mass form.
\end{proof}

Part (iii) is a statement about replacing one weight by another, for
instance an approximate conformal factor by the one it approximates, and
its content is that the resulting eigenvalue error is relative and uniform
along the spectrum. Quadrature is a different perturbation and is treated
separately. On the flat quotients there are two ways to assemble, both in
Section~\ref{ssec:quad}. With the closed-form assembly the computed pencil
is the Galerkin pencil for the interpolated weight $\widehat w$, integrated
without error, so (i) holds for it and (iii) with $\delta =
\norm{\widehat w/w - 1}_{L^\infty} = O(h^{p+1})$ brackets it against the
pencil for $w$; nothing is left to observation. With the Gauss rule only the mass form is approximated, the stiffness
integrand being polynomial; the assembled mass form is a discrete inner
product $b_h$ on $S_h$, and if $(1-\delta_h)\,b_w \le b_h \le
(1+\delta_h)\,b_w$ the argument of (iii) gives the same bracket with
$\delta_h = O(h^{2q})$ for a positive rule of order $q$ and smooth $w$
\cite[Ch.~4]{StrangFix73}, \cite{BanerjeeOsborn90}. On the hyperbolic quotients both forms are
approximated by the rule, with relative errors $\delta_K$ and $\delta_M$
of order $\rho^{-2q}$ by Section~\ref{ssec:quad}, and the same argument
gives for the computed pencil
\begin{equation}\label{eq:twoform}
  \mu_{i,h}\,\frac{1-\delta_K}{1+\delta_M}
  \;\le\; \widehat\mu_{i,h} \;\le\;
  \mu_{i,h}\,\frac{1+\delta_K}{1-\delta_M},
\end{equation}
so the computed eigenvalues lie within a relative distance
$O(\rho^{-2q})$ of the Galerkin ones, uniformly along the spectrum; the
computed pencil is not itself the conforming Rayleigh--Ritz pencil of (i),
so one-sidedness of the computed values is observed in
Section~\ref{sec:numerics} and holds up to \eqref{eq:twoform}. The
quadrature order is chosen so that the area is reproduced to roundoff,
which places $\delta_M$ below the eigenvalue errors reported. Part (ii)
fails at odd
degree on a hyperbolic quotient, where the constants are not in the space,
and then the whole spectrum is polluted; this is the reason for the parity
restriction and is measured in Section~\ref{sec:numerics}. On the Bolza octagon at level $1$ the computed zero mode is $6.7\times10^{-16}$ at $d = 4$ and $2.0\times10^{-14}$ at $d = 6$, and $1.9\times10^{-3}$ at $d = 3$ and $3.3\times10^{-5}$ at $d = 5$, where the constants are approximated rather than represented.

\subsection{Algorithm}\label{ssec:algorithm}

\begin{algorithm}[htbp]
\caption{Poisson equation and eigenvalues on a quotient surface}
\label{alg:quot}
\begin{algorithmic}[1]
\REQUIRE fundamental polygon $F$ with its side pairings; conformal factor
$w$; right-hand side $f$; degree $d$ and smoothness $r$; refinement level
\ENSURE broken coefficient vector $c$ of $u_h$, or the eigenpairs of
\eqref{eq:pencil}, with the outputs of the checks: Euler characteristic and
corner-cycle angle sums, $N - \rank J$ against \eqref{eq:dim0} or
\eqref{eq:dim1}, area defect, zero mode
\STATE \textbf{Topology.} Check the pairings: matched endpoints, corner
cycles closing with angle sum $2\pi$ and identity product, Euler
characteristic (Section~\ref{ssec:gb}).
\STATE \textbf{Mesh.} Triangulate $F$ compatibly with the pairings and
refine by midpoints; the identifications are preserved
(Section~\ref{ssec:mesh}).
\STATE \textbf{Constraints, once per $(\tri, d, r)$.} Assemble $J$ from the
interior and paired edges by \eqref{eq:Cr} with the neighbor transported
by its pairing; obtain $Z$ by rank-revealing elimination; compare
$N - \rank J$ with \eqref{eq:dim0} or \eqref{eq:dim1}.
\STATE \textbf{Stiffness, once per $(\tri, d)$.} Assemble $K$ from
\eqref{eq:elem} and form $Z^\top K Z$; neither depends on $w$.
\STATE \textbf{Weighted data.} Evaluate $w$ and $f$ at the quadrature
points and assemble $M_w c_1$, $F$, and for the eigenproblem $M_w$.
\STATE \textbf{Solve.} \eqref{eq:bordered} by a sparse direct solver, or
\eqref{eq:pencil} by shift-invert Lanczos; record $\nu$, the projected
residual, and, on the flat quotients where the stiffness matrix is
integrated without error, the one-sidedness of
Proposition~\ref{prop:exactfacts}; on the hyperbolic quotients record the
position of the computed eigenvalues relative to the reference as an
observation.
\end{algorithmic}
\end{algorithm}

\section{Error estimates}\label{sec:analysis}

The rates observed in Section~\ref{sec:numerics} follow from a local
approximation property of the spline space on the quotient together with
the standard conforming arguments. We state the hypotheses, because two of
them are specific to quotients: the approximated function is
$\Ga$-invariant, and the weight is bounded above and below on the polygon
rather than on a chart.

\begin{theorem}[Approximation on the quotient]\label{thm:approx}
Let $M = \Omega/\Ga$ be closed, or have a boundary satisfying
Assumption~\ref{ass:boundary}. Let $\tri$ be a pairing-compatible
triangulation of $F$ with mesh size
$h = \max_{T\in\tri}\operatorname{diam} T$ and smallest angle bounded below, let $d \ge 3r+2$, and
let $v \in W^{d+1,2}(X/\Ga)$. Then there is $s \in S^r_d(X/\Ga, \tri)$ with
\begin{equation}\label{eq:jackson}
  \norm{v - s}_{L^2(X/\Ga)} + h\,\abs{v - s}_{1,2,X/\Ga}
  \;\le\; C\, h^{\,d+1}\, \abs{v}_{d+1,2,X/\Ga},
\end{equation}
with $C$ depending on $d$, $r$ and the shape regularity, and for $X = \HH$
also on the diameter of $F$ in the Klein chart.
\end{theorem}

\begin{proof}
Both cases are proved by constructing a quasi-interpolant on the quotient
from a stable local determining set, and the only point that is special to
a quotient is that such a set exists there.

By Theorem~\ref{thm:quotient} the space $S^r_d(X/\Ga, \tri)$ is the space of
$\Ga$-invariant elements of $S^r_d(\widetilde{\tri})$ on the lifted
triangulation of $X$, and the lift of a paired edge of $F$ is an interior
edge of $\widetilde{\tri}$. A stable local determining set for
$S^r_d(\widetilde{\tri})$ exists for $d \ge 3r+2$
\cite[Thm.~5.24 and Ch.~8]{LaiSchumaker07}, on a triangulation with or
without boundary, it can be chosen
$\Ga$-invariantly because $\Ga$ acts on $\widetilde{\tri}$ by simplicial
isomorphisms preserving the construction, and its image in $F$ is then a
determining set for the quotient space, with the same locality and the same
stability constant. Let $Q_h$ be the associated quasi-interpolant: it
reproduces $\mathcal B_d$ on each star, is bounded on $L^\infty$ of the star
with a constant depending only on $d$, $r$ and the smallest angle, and is
local, $Q_h v|_T$ depending only on $v$ on $\mathrm{star}^{\ell}(T)$ for a
fixed $\ell = \ell(d,r)$.

For $X = \EE$ the pieces of $S^r_d$ are ordinary bivariate polynomials, and
the Bramble--Hilbert lemma \cite[Ch.~4]{BrennerScott08} on each star, combined with the locality and
boundedness of $Q_h$ and summation over $\tri$, gives \eqref{eq:jackson} in
the form
$\norm{v - Q_h v}_{L^2} + h\abs{v - Q_h v}_{1,2} \le C h^{d+1}\abs{v}_{d+1,2}$,
which is the classical estimate \cite[Ch.~10]{LaiSchumaker07} with the
stars now taken on the quotient.

For $X = \HH$ the pieces are restrictions of homogeneous polynomials, not
polynomials in a chart. Pass to the Klein chart $y = (x_1/x_0, x_2/x_0)$,
in which a geodesic triangle is a Euclidean triangle and
\begin{equation*}
  B^d_\alpha(x)\big|_{y}
  = \bigl(1 - \abs{y}^2\bigr)^{-d/2} \, p_\alpha(y),
  \qquad p_\alpha \in \mathcal P_d ,
\end{equation*}
so that the chart image of $S^r_d$ is $\omega_d \mathcal P_d$ pieces with
the single fixed weight $\omega_d(y) = (1-\abs{y}^2)^{-d/2}$, smooth and
bounded above and below on the compact set $\overline{F_K}$, the chart image
of the polygon, together with all its derivatives. Apply the planar argument
to $v/\omega_d$ and multiply back: the norms of $v$ and $v/\omega_d$ are
equivalent on $\overline{F_K}$ with constants depending on $d$ and on
$\max_{\overline{F_K}}\abs{y} < 1$, that is on the diameter of $F$ in the
chart, and the hyperbolic and Euclidean volume elements and gradients are
likewise comparable there. This gives \eqref{eq:jackson} with the stated
constant. The constant depends on $\max\abs{y}$ and degrades as the polygon
approaches the ideal boundary, which for the fixed surfaces of this paper
is a fixed constant.
\end{proof}

\begin{corollary}[Rates]\label{cor:rates}
Let $X/\Ga$ be closed or satisfy Assumption~\ref{ass:boundary}, let
$w \in C^\infty$ with $0 < w_{\min} \le w \le w_{\max}$ on $F$, let the
hypotheses of Theorem~\ref{thm:approx} hold, and let $u$ solve
\eqref{eq:poissonW} with $u \in W^{d+1,2}(X/\Ga)$. Then
\begin{equation}\label{eq:rates}
  \abs{u - u_h}_{1,2,M} \le C h^{\,d}\,\abs{u}_{d+1,2,X/\Ga}, \qquad
  \norm{u - u_h}_{L^2(M)} \le C h^{\,d+1}\,\abs{u}_{d+1,2,X/\Ga},
\end{equation}
with $C$ depending in addition on $w_{\min}$, $w_{\max}$ and
$\norm{w}_{C^1}$. If $\mu$ is an eigenvalue of \eqref{eq:evpW} whose
eigenspace lies in $W^{d+1,2}(X/\Ga)$, the discrete eigenvalues converging
to $\mu$ satisfy $0 \le \mu_h - \mu \le C h^{\,2d}$.
\end{corollary}

\begin{proof}
The energy estimate is C\'ea's lemma on the $w$-mean-zero subspace, where
$a$ is coercive by Section~\ref{ssec:weak}, together with
\eqref{eq:jackson} and the identity $a = $ the energy of $M$ from
Lemma~\ref{lem:transplant}. For the $L^2$ estimate let $e = u - u_h$ made
$w$-mean-free and let $z$ solve $-\Delta_X z = w e$ with $b_w(z,1) = 0$;
elliptic regularity on the closed manifold $X/\Ga$, or for the Neumann
problem on the compact manifold with smooth boundary of
Assumption~\ref{ass:boundary}, \cite[Ch.~5]{Taylor11} gives $\norm{z}_{W^{2,2}} \le C w_{\max}
\norm{e}_{L^2}$, Galerkin orthogonality gives $b_w(e,e) = a(z - z_h, e)$
for every $z_h \in S_h$, and \eqref{eq:jackson} with $d$ replaced by $1$
bounds the best approximation of $z$ in energy by $C h \norm{z}_{W^{2,2}}$;
dividing by $\norm{e}_{L^2_w} \ge w_{\min}^{1/2}\norm{e}_{L^2}$ and using
the energy estimate gives the $L^2$ rate, which
Lemma~\ref{lem:transplant} transfers to $M$. The eigenvalue statement is
the Babu\v{s}ka--Osborn estimate for conforming approximation of a
symmetric pencil with compact solution operator
\cite[Sec.~7]{BabuskaOsborn91}: the eigenvalue error is bounded by the
square of the best energy approximation of the eigenspace, which
\eqref{eq:jackson} bounds by $h^{\,d}$. One-sidedness is
Proposition~\ref{prop:exactfacts}(i).
\end{proof}

Two remarks distinguish this from the surface finite element setting. There
is no geometric consistency term: the polygon and its identifications are
represented without approximation at every refinement level
(Section~\ref{ssec:mesh}), so the only variational crime is quadrature: on
the flat quotients of the mass form alone, the stiffness integrand being
polynomial, and on the hyperbolic quotients of both forms, as discussed
after Proposition~\ref{prop:exactfacts}. And for a fixed quotient $X/\Ga$ and mesh family, the
conformal factor enters the constants of \eqref{eq:rates} only through
$w_{\min}$, $w_{\max}$ and $\norm{w}_{C^1}$; the dependence on the
quotient itself, through the shape regularity, the Klein-chart diameter of
$F$ in the hyperbolic case and the coercivity constant $\mu_1(M)$, is that
of the underlying conforming method and is not uniform over all
quotients, as the genus ladder of Section~\ref{ssec:num-ladder} shows.
The rates themselves are the same on every quotient, which is what
Section~\ref{sec:numerics} observes on the torus, the Klein bottle and the
M\"obius band.

\subsection{Conditioning and cost}\label{ssec:cond}

The estimates above concern the solution of \eqref{eq:bordered} and
\eqref{eq:pencil}, and the constrained form raises the question of whether
the chosen locally supported null-space basis preserves the refinement
scaling expected of a second-order problem. Table~\ref{tab:cond} examines
this for the torus on the criss-cross mesh, reporting
the spectral condition number of the reduced operator $Z^\top(K + M_w)Z$,
which is the relevant quantity for the source problem, and of the reduced
mass matrix $Z^\top M_w Z$, which governs the eigensolve. The first grows
like $h^{-2}$, the rate of a second-order problem in any conforming space:
the measured factors per halving of $h$ are $3.99$ and $4.00$ at $d = 2$
and $3.98$ and $4.00$ at $d = 6$, $r = 1$. The
second is independent of $h$, as it must be for a mass matrix in a
locally supported basis, and grows with the degree, by a factor near
$20$ per step of two in $d$, which is the conditioning of the Bernstein
basis itself and not an effect of the constraints.

The cost of the constraint layer is also independent of the refinement:
$Z$ has $3.00$ and $4.90$ nonzeros per column at $(d,r) = (2,0)$ and
$(6,1)$ and $Z^\top K Z$ has $11.5$ and $55.2$ per row, identical at every
level, so the reduction generates no level-dependent fill, and the assembly
and elimination are performed once per $(\tri, d, r)$ and reused for every
conformal factor on that quotient.

\begin{table}[htbp]
\centering
\caption{Conditioning and sparsity on the torus, criss-cross mesh with
$n \times n$ cells and the flat metric. The condition number of
$Z^\top(K+M_w)Z$ grows like $h^{-2}$; that of the reduced mass matrix is
independent of $h$. The nonzero counts per column of $Z$ and per row of
$Z^\top K Z$ do not change with the level.}
\label{tab:cond}
\small
\begin{tabular}{llrrrll}
\toprule
$(d,r)$ & $n$ & $\dim S_h$ & nnz$(Z)$/col & nnz$(Z^\top K Z)$/row
 & $\kappa(Z^\top(K{+}M_w)Z)$ & $\kappa(Z^\top M_w Z)$ \\
\midrule
$(2,0)$ & 4 & 128 & 3.00 & 11.5 & $6.43\times10^{2}$ & $3.14\times10^{1}$ \\
 & 8 & 512 & 3.00 & 11.5 & $2.56\times10^{3}$ & $3.14\times10^{1}$ \\
 & 16 & 2048 & 3.00 & 11.5 & $1.03\times10^{4}$ & $3.14\times10^{1}$ \\
\midrule
$(6,1)$ & 4 & 656 & 4.90 & 55.2 & $7.16\times10^{3}$ & $9.51\times10^{3}$ \\
 & 8 & 2624 & 4.90 & 55.2 & $2.85\times10^{4}$ & $9.58\times10^{3}$ \\
 & 16 & 10496 & 4.90 & 55.2 & $1.14\times10^{5}$ & $9.60\times10^{3}$ \\
\bottomrule
\end{tabular}
\end{table}

\section{Numerical experiments}\label{sec:numerics}

The surfaces, by genus: in genus one,
with the flat plane as model, the torus, the Klein bottle and the M\"obius
band (Sections~\ref{ssec:flatspectra} to~\ref{ssec:num-dtorus}); in genus
two and above, with the hyperbolic plane as model, the Bolza surface and
the regular-polygon surfaces of the genus ladder
(Sections~\ref{ssec:num-bolza} and~\ref{ssec:num-ladder}). Every
subsection heading names its genus. The order follows the two channels:
the topology alone, through closed-form spectra; the geometry, through the
Poisson problem and eigenvalues on conformal quotients; then the
hyperbolic case, where both are present and the reference is external.
All genus-one computations use the criss-cross
mesh of the unit square with $n\times n$ cells, conical Gauss quadrature
with $d+4$ points per direction, the bordered null-space system of
Section~\ref{sec:discrete}, and the errors of Lemma~\ref{lem:transplant},
the $L^2(M)$ error being the $w$-weighted $L^2$ error on the square and the
$H^1(M)$ error the flat Dirichlet error.

\subsection{Genus one: the Poisson equation on the conformal torus and Klein bottle}\label{ssec:num-poisson}

Test 1 of the genus-zero paper is repeated on the torus and the Klein
bottle: the solution $u$ is prescribed on the quotient, not a
polynomial, and $f = -\Delta_M u = -e^{-2\lambda}\Delta_{\EE}u$ is computed
symbolically, so that the product $wf$ in the load vector is $-\Delta_{\EE}u$
and contains no factor; the metric then enters only the constraint vector
and the norm of the error. Table~\ref{tab:poisson-torus} gives the
conformal torus and Table~\ref{tab:poisson-klein} the conformal Klein
bottle. The $H^1(M)$ rates are $2.0$, $4.0$ and $6.1$ for $d = 2, 4, 6$ and the
$L^2(M)$ rates $3.0$, $5.0$ and $7.2$ on both quotients; the energy errors
of the flat and the conformal torus agree to the digits shown, as
Lemma~\ref{lem:transplant} predicts for a load vector without the factor,
the multiplier $\nu$ is below $10^{-13}$ in every row, and the Klein
bottle rows are the first in which a glide reflection carries a
nontrivial metric through the $C^1$ rows.

\begin{table}[htbp]
\centering
\caption{Poisson Test 1 on the torus $[0,1]^2/\Z^2$ with the conformal metric $e^{2\lambda}g_{\EE}$, $\lambda = 0.3\cos 2\pi x_1 + 0.2\sin 2\pi x_2$; prescribed solution $u = \sin 2\pi x_1\cos 4\pi x_2 + \tfrac12\cos 2\pi(x_1+x_2)$, criss-cross mesh with $n\times n$ cells. Errors in $L^2(M)$ and the $H^1(M)$ seminorm with rates over the last refinement. The same computation with the flat metric gives the same energy errors to the digits shown, since the load vector of Test 1 contains $-\Delta_{\EE}u$ and no factor.}
\label{tab:poisson-torus}
\footnotesize
\begin{tabular}{llrrll}
\toprule
$(d,r)$ & $n$ & $\dim S_h$ & & $L^2(M)$ (rate) & $H^1(M)$ (rate) \\
\midrule
$(2,0)$ & 4 & 128 & & $4.32\times10^{-2}$ & $1.66\times10^{0}$ \\
 & 8 & 512 & & $5.97\times10^{-3}$ (2.85) & $4.13\times10^{-1}$ (2.01) \\
 & 16 & 2048 & & $8.01\times10^{-4}$ (2.90) & $1.07\times10^{-1}$ (1.95) \\
 & 32 & 8192 & & $1.02\times10^{-4}$ (2.97) & $2.69\times10^{-2}$ (1.99) \\
\midrule
$(4,0)$ & 4 & 512 & & $1.04\times10^{-3}$ & $6.64\times10^{-2}$ \\
 & 8 & 2048 & & $3.18\times10^{-5}$ (5.03) & $3.97\times10^{-3}$ (4.06) \\
 & 16 & 8192 & & $1.03\times10^{-6}$ (4.95) & $2.54\times10^{-4}$ (3.97) \\
 & 32 & 32768 & & $3.24\times10^{-8}$ (4.99) & $1.60\times10^{-5}$ (3.99) \\
\midrule
$(6,1)$ & 4 & 656 & & $3.30\times10^{-5}$ & $2.22\times10^{-3}$ \\
 & 8 & 2624 & & $1.59\times10^{-7}$ (7.69) & $2.38\times10^{-5}$ (6.54) \\
 & 16 & 10496 & & $1.09\times10^{-9}$ (7.19) & $3.43\times10^{-7}$ (6.12) \\
\bottomrule
\end{tabular}
\end{table}

\begin{table}[htbp]
\centering
\caption{Poisson Test 1 on the Klein bottle with the conformal metric $e^{2\lambda}g_{\EE}$, $\lambda = 0.3\cos 2\pi x_1\cos 2\pi x_2$, which is invariant under the glide; prescribed solution $u = \sin 2\pi x_1\sin\pi x_2 + \cos 2\pi x_1\cos 2\pi x_2$, a smooth function on the Klein bottle.}
\label{tab:poisson-klein}
\footnotesize
\setlength{\tabcolsep}{3pt}
\begin{tabular}{llrrll}
\toprule
$(d,r)$ & $n$ & $h^{-1}$ & $\dim S_h$ & \multicolumn{2}{c}{conformal Klein bottle} \\
\cmidrule(lr){5-6}
 & & & & $L^2(M)$ (rate) & $H^1(M)$ (rate) \\
\midrule
$(2,0)$ & 4 & 4 & 128 & $1.11\times10^{-2}$ & $4.08\times10^{-1}$ \\
 & 8 & 8 & 512 & $1.51\times10^{-3}$ (2.88) & $1.07\times10^{-1}$ (1.94) \\
 & 16 & 16 & 2048 & $1.93\times10^{-4}$ (2.96) & $2.70\times10^{-2}$ (1.98) \\
 & 32 & 32 & 8192 & $2.43\times10^{-5}$ (2.99) & $6.76\times10^{-3}$ (2.00) \\
\midrule
$(4,0)$ & 4 & 4 & 512 & $7.15\times10^{-5}$ & $4.84\times10^{-3}$ \\
 & 8 & 8 & 2048 & $2.33\times10^{-6}$ (4.94) & $3.11\times10^{-4}$ (3.96) \\
 & 16 & 16 & 8192 & $7.35\times10^{-8}$ (4.98) & $1.96\times10^{-5}$ (3.99) \\
 & 32 & 32 & 32768 & $2.30\times10^{-9}$ (5.00) & $1.23\times10^{-6}$ (4.00) \\
\midrule
$(6,1)$ & 4 & 4 & 656 & $3.57\times10^{-7}$ & $3.20\times10^{-5}$ \\
 & 8 & 8 & 2624 & $2.44\times10^{-9}$ (7.20) & $4.61\times10^{-7}$ (6.12) \\
 & 16 & 16 & 10496 & $1.83\times10^{-11}$ (7.06) & $7.03\times10^{-9}$ (6.04) \\
\bottomrule
\end{tabular}
\end{table}

\subsection{Genus one with boundary: the eigenvalue problem on the conformal M\"obius band}\label{ssec:num-mobius}

The M\"obius band is the quotient with a boundary, covered by
Assumption~\ref{ass:boundary} since its boundary is one closed straight
line of the plane, and computed as the Neumann problem of
Section~\ref{ssec:weak}; Corollary~\ref{cor:rates} applies to it, and the
rates below are the first test of the boundary case. It has a
glide-reflection pairing and, in the flat metric, a closed-form spectrum $\pi^2(m^2+n^2)$,
$m+n$ even (Section~\ref{ssec:flatspectra}). With the conformal factor $\lambda =
0.3\cos 2\pi x_1\cos 2\pi(x_2-\tfrac12)$, invariant under the glide, the
spectrum has no closed form, and the reference is a Galerkin solve in the
Fourier--Neumann basis $\cos(\pi m x_1)\cos(n\pi x_2)$,
$\sin(\pi m x_1)\cos(n\pi x_2)$ on the double cover $[0,2]\times[0,1]$,
restricted to the glide-invariant modes $m+n$ even, in which the stiffness
form is diagonal and the weight is integrated by Gauss quadrature; with
$\abs{m}, n \le 30$ it is self-converged to $2\times10^{-11}$. The purpose
is to test the paired $C^r$ rows across a glide reflection with a
nontrivial metric on an eigenvalue problem, where the multiplicities
carry information: the flat band's double first eigenvalue $2\pi^2 =
19.739$ is split by the factor into $16.220$ and $21.848$, and the spline
pencil reproduces the split. Table~\ref{tab:mobius} gives the first
eigenvalues and the maximum relative error over $\mu_1$ to $\mu_8$: the
rates are $3.97$, $7.88$ and $11.4$ for $d = 2, 4, 6$, the last from the
coarsest pair, since at $n = 16$ the $(6,1)$ error $1.9\times10^{-13}$ is
at the accuracy of the reference.

\begin{table}[htbp]
\centering
\caption{Laplace--Beltrami eigenvalues on the M\"obius band $[0,1]^2/\{(x_1,x_2)\sim(x_1+1,\,1-x_2)\}$ with free sides and the conformal metric $e^{2\lambda}g_{\EE}$, $\lambda = 0.3\cos 2\pi x_1\cos 2\pi(x_2-\tfrac12)$, which is invariant under the glide. Reference: Fourier--Neumann Galerkin on the double cover restricted to the glide-invariant modes, $m+n$ even, $\abs{m},n\le 30$, self-converged to $2\times10^{-11}$. The error is the maximum relative error over $\mu_1,\dots,\mu_8$; rates against $2d$. In the flat metric the first eigenvalue $2\pi^2$ is double; the conformal factor splits it into $16.2197$ and $21.8482$.}
\label{tab:mobius}
\footnotesize
\begin{tabular}{llrrlllll}
\toprule
$(d,r)$ & $n$ & $\dim S_h$ & $\mu_1$ & $\mu_2$ & $\mu_3$ & $\mu_4$ & max rel.\ error & rate ($2d$) \\
\midrule
$(2,0)$ & 4 & 136 & 16.232182 & 21.862298 & 28.472943 & 38.275836 & $1.37\times10^{-2}$ &  \\
 & 8 & 528 & 16.220453 & 21.849319 & 28.367977 & 38.169104 & $1.23\times10^{-3}$ & 3.48 \\
 & 16 & 2080 & 16.219725 & 21.848281 & 28.361549 & 38.160099 & $8.20\times10^{-5}$ & 3.90 \\
 & 32 & 8256 & 16.219679 & 21.848213 & 28.361134 & 38.159515 & $5.22\times10^{-6}$ & 3.97 \\
\midrule
$(4,0)$ & 4 & 528 & 16.219681 & 21.848212 & 28.361155 & 38.159509 & $1.84\times10^{-5}$ &  \\
 & 8 & 2080 & 16.219676 & 21.848209 & 28.361106 & 38.159476 & $8.55\times10^{-8}$ & 7.75 \\
 & 16 & 8256 & 16.219676 & 21.848209 & 28.361106 & 38.159475 & $3.89\times10^{-10}$ & 7.78 \\
 & 32 & 32896 & 16.219676 & 21.848209 & 28.361106 & 38.159475 & $1.65\times10^{-12}$ & 7.88 \\
\midrule
$(6,1)$ & 4 & 696 & 16.219676 & 21.848209 & 28.361106 & 38.159475 & $4.41\times10^{-8}$ &  \\
 & 8 & 2704 & 16.219676 & 21.848209 & 28.361106 & 38.159475 & $1.66\times10^{-11}$ & 11.37 \\
 & 16 & 10656 & 16.219676 & 21.848209 & 28.361106 & 38.159475 & $1.85\times10^{-13}$ & 6.49 \\
\midrule
reference & & & 16.219676 & 21.848209 & 28.361106 & 38.159475 & & \\
\bottomrule
\end{tabular}
\end{table}

\begin{figure}[htbp]
\centering
\begin{minipage}[t]{0.31\textwidth}\centering\includegraphics[width=\linewidth]{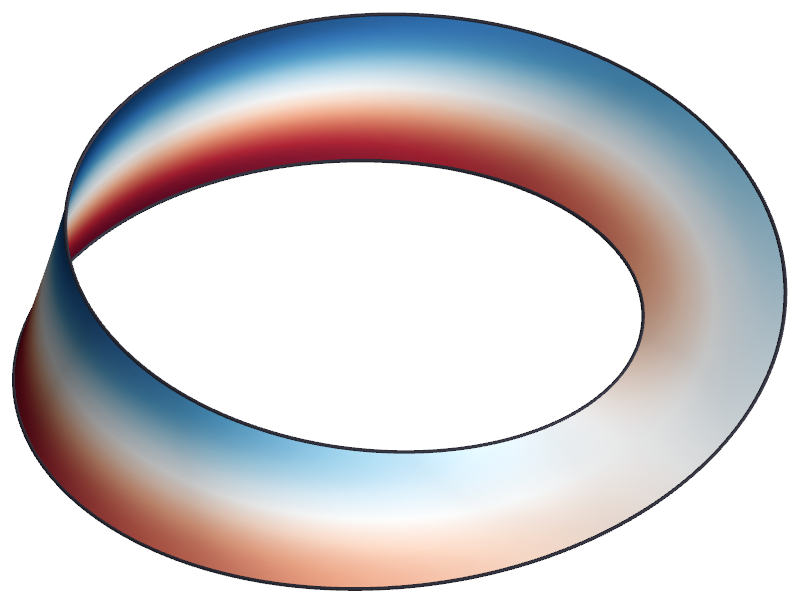}\\[2pt]{\small low: $\mu_1 = 16.2197$}\end{minipage}\hfill
\begin{minipage}[t]{0.31\textwidth}\centering\includegraphics[width=\linewidth]{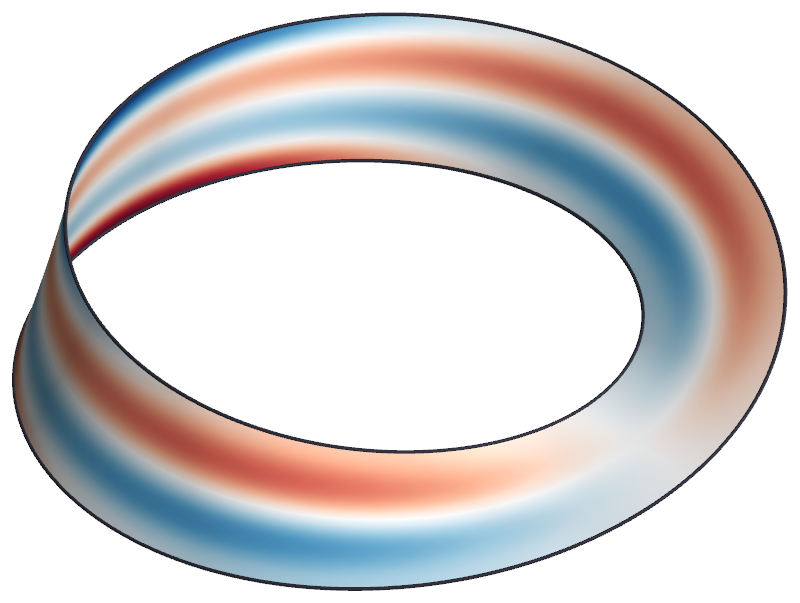}\\[2pt]{\small medium: $\mu_9 = 84.1317$}\end{minipage}\hfill
\begin{minipage}[t]{0.31\textwidth}\centering\includegraphics[width=\linewidth]{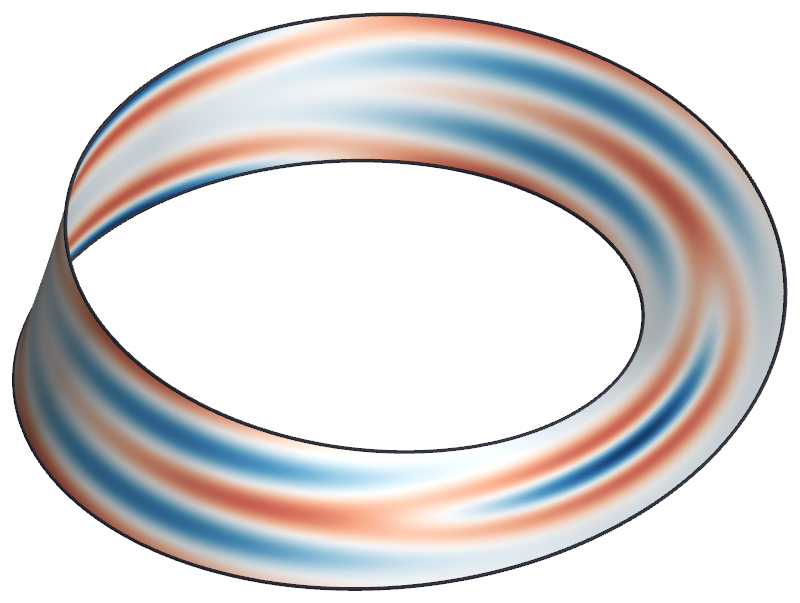}\\[2pt]{\small high: $\mu_{25} = 272.854$}\end{minipage}
\caption{Eigenfunctions of the conformal M\"obius band at three points of
the spectrum, $d = 6$, $r = 1$, $n = 12$, drawn on a half-twisted band in
$\R^3$ for display; the computed metric is $e^{2\lambda}g_{\EE}$ on the
square, which is not the metric of the drawn band. The nodal sets refine
with the eigenvalue, the boundary circle and the half twist stay visible,
and the fields close up across the glide, which a failure of the paired
rows would break at the seam. Common color scale; sign arbitrary.}
\label{fig:mobius-modes}
\end{figure}

\subsection{Genus one: an embedded discocyte torus}\label{ssec:num-dtorus}

\begin{figure}[htbp]
\centering
\begin{minipage}[t]{0.44\textwidth}\centering\includegraphics[width=\linewidth]{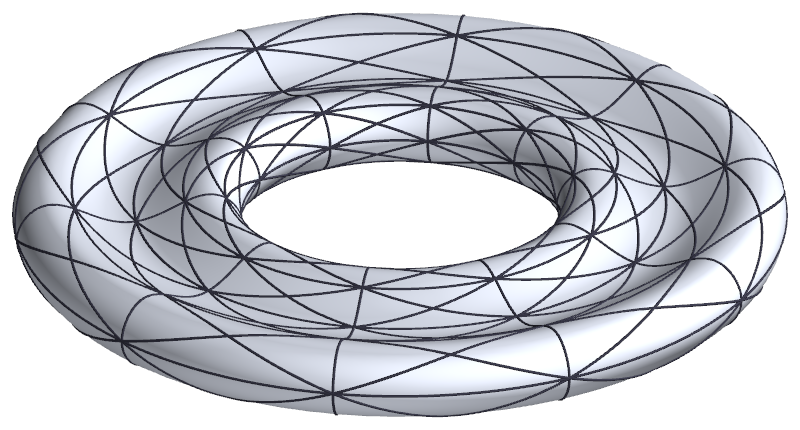}\\[2pt]{\small the surface with the mesh of the flat torus carried through the conformal map}\end{minipage}\hspace{0.03\textwidth}
\begin{minipage}[t]{0.44\textwidth}\centering\includegraphics[width=\linewidth]{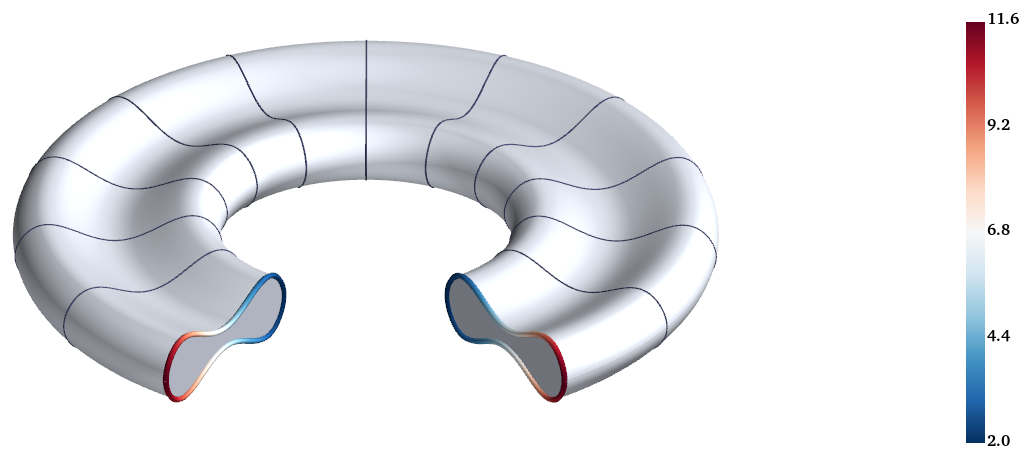}\\[2pt]{\small cut open at two meridians: the biconcave section, cut curves colored by $w$ from $2.0$ to $11.6$}\end{minipage}
\caption{The discocyte torus \eqref{eq:dtorus} embedded in $\R^3$ for
display. Left: the criss-cross mesh of the flat torus carried through the
conformal map, its cells equal in the flat metric and spaced on the
surface by the factor $w = \rho^2$. Right: the surface cut open so that the
cross-section is seen. The assembly never leaves the rectangle.}
\label{fig:dtorus}
\end{figure}

\begin{figure}[htbp]
\centering
\begin{minipage}[t]{0.31\textwidth}\centering\includegraphics[width=\linewidth]{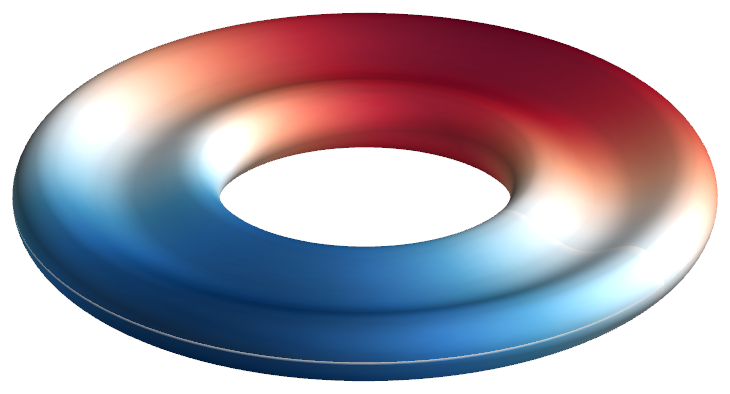}\\[2pt]{\small $\mu_1 = 0.181376$}\end{minipage}\hfill
\begin{minipage}[t]{0.31\textwidth}\centering\includegraphics[width=\linewidth]{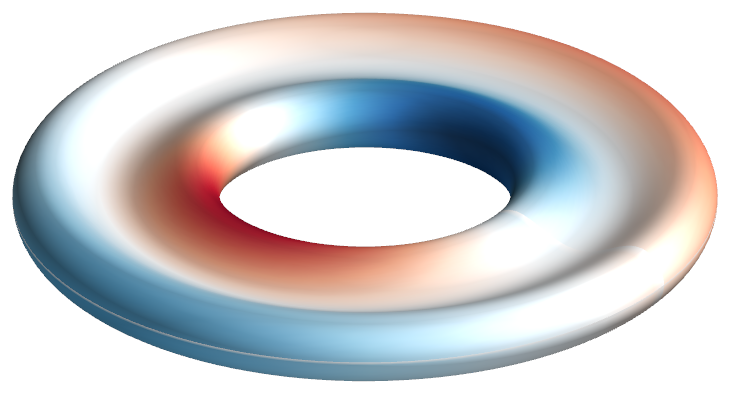}\\[2pt]{\small $\mu_{12} = 2.012077$}\end{minipage}\hfill
\begin{minipage}[t]{0.31\textwidth}\centering\includegraphics[width=\linewidth]{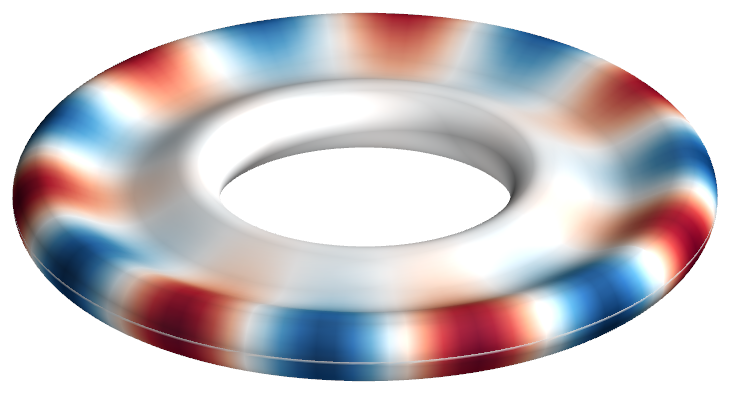}\\[2pt]{\small $\mu_{30} = 5.801418$}\end{minipage}
\caption{Eigenfunctions of the discocyte torus at three points of the
spectrum, $d = 6$, $r = 1$ on a $12\times12$ mesh of the flat torus, drawn
on the surface with a common color scale; the fields close up across both
identifications. Sign arbitrary.}
\label{fig:dtorusmodes}
\end{figure}

The conformal factor \eqref{eq:torusw} of a torus of revolution is
particularly simple, so we test the construction of
Section~\ref{ssec:instances} on a surface whose generating curve is not a
circle. Let $\Sigma$ be the torus of revolution generated by
\begin{equation}\label{eq:dtorus}
  \rho(t) = D + R\cos t, \qquad
  z(t) = \tfrac12\,h(R\cos t)\,\sin t, \qquad
  h(r) = c_0 + c_2\Bigl(\frac{r}{R}\Bigr)^2 + c_4\Bigl(\frac{r}{R}\Bigr)^4,
  \qquad t \in [0, 2\pi),
\end{equation}
revolved about an axis at distance $D = 2.4$ from the center of the
profile, with $R = 1$ and the red-cell coefficients $c_0 = 0.207$,
$c_2 = 2.003$, $c_4 = -1.123$ of Evans and Fung \cite{EvansFung72}. The
generating curve is the meridian outline of a discocyte, the biconcave
profile of the red blood cell used in the genus-zero paper
\cite{Kap26genus0}, and $\Sigma$ is that profile bent into a torus, a shape
red cells occasionally take. The curve is regular, with speed between
$0.54$ and $1.05$ and curvature at most $4.0$. Its metric is
$(\rho'^2 + z'^2)\,dt^2 + \rho^2\,d\phi^2$, and the conformal variable
$u(t) = \int_0^t \sqrt{\rho'^2 + z'^2}\,/\,\rho\;ds$ makes it
$\rho^2(du^2 + d\phi^2)$. Thus $\Sigma$ is the flat torus
$[0, U] \times [0, 2\pi]$ with $U = u(2\pi) = 2.223997463$, of modulus
$\tau = 0.353960\,i$, carrying the conformal factor $w = \rho(t(u))^2$,
which oscillates with $\osc\lambda = 0.887$ and radius ratio
$\rho_{\max}/\rho_{\min} = 3.4/1.4$. The inverse $t(u)$ is computed once by quadrature and cubic spline
interpolation on $2\times10^4$ nodes and evaluated at the quadrature
points; its error is below $10^{-12}$, well under the spline errors
reported, and the area reproduced to ten digits below confirms it. Figure~\ref{fig:dtorus} shows the surface with this mesh and cut open,
and Figure~\ref{fig:dtorusmodes} three of its eigenfunctions.

Table~\ref{tab:dtorus} reports the computation. The area $\int_F w \dA$ reproduces the closed-form surface area
$74.3252255767$ to ten digits, a test of the conformal construction
independent of the spectrum, and the eigenvalues agree to ten digits
across the last three rows, which differ in degree, smoothness and mesh,
so those digits are resolved. The pairs are the azimuthal modes
$e^{\pm\mathrm{i}\phi}$ exchanged by the reflection $\phi\mapsto-\phi$.
Nothing in the assembly changes between this surface and the flat torus
of Section~\ref{ssec:num-poisson}: the mesh, the smoothness matrix and the
stiffness matrix are the same, and the geometry enters only through $w$
at the quadrature points.

\begin{table}[htbp]
\centering
\caption{The discocyte torus \eqref{eq:dtorus}: the first, third and fifth
positive eigenvalues of the Laplace--Beltrami operator computed on the flat
torus $[0,U]\times[0,2\pi]$ with the conformal factor $w = \rho^2$, and the
area $\int_F w\dA$, whose closed-form value is $74.3252255767$. The
eigenvalues come in pairs, $\mu_1 = \mu_2$ and $\mu_3 = \mu_4$, the
azimuthal modes $e^{\pm\mathrm{i}\phi}$; $\mu_5$ is axisymmetric. The digits
stable across the last three rows, which differ in degree, smoothness and
mesh, are those the computation resolves.}
\label{tab:dtorus}
\footnotesize
\setlength{\tabcolsep}{4pt}
\begin{tabular}{llrllll}
\toprule
$(d,r)$ & $n$ & $\dim S_h$ & area & $\mu_1 = \mu_2$ & $\mu_3 = \mu_4$ & $\mu_5$ \\
\midrule
$(2,0)$ & 8 & 512 & 74.3252255759 & 0.1814488241 & 0.6665909609 & 1.3784333938 \\
 & 16 & 2048 & 74.3252255777 & 0.1813804583 & 0.6632270037 & 1.3496386477 \\
\midrule
$(4,0)$ & 8 & 2048 & 74.3252255753 & 0.1813757751 & 0.6629779637 & 1.3472887073 \\
 & 16 & 8192 & 74.3252255767 & 0.1813757738 & 0.6629775974 & 1.3472729341 \\
\midrule
$(6,1)$ & 8 & 2624 & 74.3252255759 & 0.1813757738 & 0.6629775961 & 1.3472728660 \\
 & 12 & 5904 & 74.3252255767 & 0.1813757738 & 0.6629775958 & 1.3472728607 \\
\midrule
$(10,1)$ & 6 & 5220 & 74.3252255767 & 0.1813757738 & 0.6629775958 & 1.3472728607 \\
\bottomrule
\end{tabular}
\end{table}

The same computation was repeated with the closed-form assembly of
Section~\ref{ssec:quad}, the weight replaced by its Bernstein interpolant
of degree $p = d+2$ and no quadrature anywhere. The two assemblies agree
in $\mu_1$ to $3\times10^{-9}$ at $(4,0)$, $n = 16$ and $2\times10^{-8}$
at $(6,1)$, $n = 12$, and to $9\times10^{-7}$ and $1.2\times10^{-6}$ at
$n = 8$, with the area behaving the same way, and the difference is the
interpolation error of the weight, which has large derivatives near the
dimples of the profile; it enters as the $\delta$ of
Proposition~\ref{prop:exactfacts}(iii) and decreases with $h$. The
closed-form assembly is the one for which the flat theory of
Section~\ref{sec:discrete} holds with nothing observed; the Gauss-rule
assembly is the more accurate of the two at coarse meshes, and the tables
above report it.

\subsection{Genus one: comparison with surface finite elements at equal degree}\label{ssec:num-fem}

The surface is embedded, so the parametric surface finite element method
applies to it, and the comparison can be made at equal polynomial degree,
which parity forbids on the curved models. For $k = 2, 4, 6$ Lagrange
elements of degree $k$ are assembled on the same parameter mesh in two
ways: on the polyhedral surface whose vertices lie on $\Sigma$, with the
geometry interpolated at degree one, and isoparametrically, with the
geometry interpolated at degree $k$ from nodes on $\Sigma$
\cite{Dziuk88, Demlow09}. Against them stands the conformal space
$S^0_k$ of Table~\ref{tab:dtorus}, which on a triangle mesh is the same
Lagrange space $P_k$; the only difference between the three columns of
Table~\ref{tab:isocmp} is therefore how the geometry enters, and the
purpose of the experiment is to measure that difference alone. The
reference is $\mu_1 = 0.1813757738$, on which the last three rows of
Table~\ref{tab:dtorus} agree, and the area is compared with its
closed-form value.

Three things are read from the table. On flat facets the error is the
geometric error of order $h^2$, and raising the degree from $2$ to $6$
changes neither the area nor the eigenvalue beyond the fourth digit: at
$96\times48$ all three degrees give $3.3\times10^{-3}$ in area and
$2.9\times10^{-3}$ in $\mu_1$. Isoparametric elements recover the order of
the geometry, reaching $1.9\times10^{-9}$ in $\mu_1$ at $k = 4$ on $73728$
unknowns and $1.5\times10^{-9}$ at $k = 6$ on $41472$. The conformal
splines reach the same accuracy with fewer unknowns because no geometric
error is present: $S^0_4$ is below $10^{-10}$ on $8192$ unknowns, and
$S^1_6$ on $2624$. This is the
comparison the analysis of Section~\ref{sec:analysis} predicts, and it is
made at equal degree and on the same mesh.

\begin{table}[htbp]
\centering
\caption{Equal-degree comparison on the discocyte torus \eqref{eq:dtorus}.
For $k = 2, 4, 6$, Lagrange elements of degree $k$ are run on the
polyhedral surface interpolating the parameter mesh (geometry of degree
$1$) and isoparametrically (geometry of degree $k$), and the conformal
spline space $S^0_k$ on the flat torus with the factor $w$, which on a
triangle mesh is the same space $P_k$ with the geometry carried by $w$.
Errors are relative to $\mu_1 = 0.1813757738$, on which the last three
rows of Table~\ref{tab:dtorus} agree, and to the closed-form area
$74.3252255767$. The flat-facet rows are limited to the geometric error of
order $h^2$ whatever the degree; the isoparametric rows improve with the
degree of the geometry; the conformal rows carry no geometric error.}
\label{tab:isocmp}
\footnotesize
\setlength{\tabcolsep}{4pt}
\begin{tabular}{rlrll}
\toprule
$k$ & method & unknowns & area rel.\ error & $\mu_1$ rel.\ error \\
\midrule
2 & $P_2$, flat facets, $24\times12$ & 1164 & $5.1\times10^{-2}$ & $4.8\times10^{-2}$ \\
 & $P_2$, flat facets, $48\times24$ & 4608 & $1.3\times10^{-2}$ & $1.2\times10^{-2}$ \\
 & $P_2$, flat facets, $96\times48$ & 18432 & $3.3\times10^{-3}$ & $2.9\times10^{-3}$ \\
 & $P_2$, isoparametric, $24\times12$ & 1164 & $6.1\times10^{-4}$ & $5.2\times10^{-4}$ \\
 & $P_2$, isoparametric, $48\times24$ & 4608 & $4.3\times10^{-5}$ & $3.5\times10^{-5}$ \\
 & $P_2$, isoparametric, $96\times48$ & 18432 & $2.7\times10^{-6}$ & $2.2\times10^{-6}$ \\
 & $S^{0}_{2}$ conformal, $n=8$ & 512 & $1.1\times10^{-11}$ & $4.0\times10^{-4}$ \\
 & $S^{0}_{2}$ conformal, $n=16$ & 2048 & $1.3\times10^{-11}$ & $2.6\times10^{-5}$ \\
\midrule
4 & $P_4$, flat facets, $24\times12$ & 4620 & $5.1\times10^{-2}$ & $4.6\times10^{-2}$ \\
 & $P_4$, flat facets, $48\times24$ & 18432 & $1.3\times10^{-2}$ & $1.2\times10^{-2}$ \\
 & $P_4$, flat facets, $96\times48$ & 73728 & $3.3\times10^{-3}$ & $2.9\times10^{-3}$ \\
 & $P_4$, isoparametric, $24\times12$ & 4620 & $9.5\times10^{-6}$ & $6.8\times10^{-6}$ \\
 & $P_4$, isoparametric, $48\times24$ & 18432 & $2.4\times10^{-7}$ & $1.3\times10^{-7}$ \\
 & $P_4$, isoparametric, $96\times48$ & 73728 & $3.6\times10^{-9}$ & $1.9\times10^{-9}$ \\
 & $S^{0}_{4}$ conformal, $n=8$ & 2048 & $1.9\times10^{-11}$ & $6.9\times10^{-9}$ \\
 & $S^{0}_{4}$ conformal, $n=16$ & 8192 & $1.8\times10^{-13}$ & $6.0\times10^{-11}$ \\
\midrule
6 & $P_6$, flat facets, $24\times12$ & 10380 & $5.1\times10^{-2}$ & $4.6\times10^{-2}$ \\
 & $P_6$, flat facets, $48\times24$ & 41472 & $1.3\times10^{-2}$ & $1.2\times10^{-2}$ \\
 & $P_6$, isoparametric, $24\times12$ & 10380 & $3.1\times10^{-7}$ & $2.5\times10^{-7}$ \\
 & $P_6$, isoparametric, $48\times24$ & 41472 & $2.8\times10^{-9}$ & $1.5\times10^{-9}$ \\
 & $S^{1}_{6}$ conformal, $n=8$ & 2624 & $1.1\times10^{-11}$ & $1.3\times10^{-10}$ \\
 & $S^{1}_{6}$ conformal, $n=12$ & 5904 & $6.6\times10^{-13}$ & $<10^{-10}$ \\
\bottomrule
\end{tabular}
\end{table}

\subsection{Genus two: the Bolza surface}\label{ssec:num-bolza}

The Bolza surface is the quotient of $\HH$ by the group generated by the
opposite-side pairings of the regular octagon with angles $\pi/4$
(Figure~\ref{fig:octpair}), a closed orientable two-manifold of genus two,
a sphere with two handles, carrying a hyperbolic metric of area $4\pi$. It
is the genus-two surface whose spectrum is known to high precision: Strohmaier and
Uski \cite{StrohmaierUski13} give $\mu_1 = 3.8388872588421995$ with
multiplicity three. The experiment tests the two layers where the hyperbolic case differs
from the flat one, the corner-cycle closure of the pairings and the
Klein-chart quadrature of the area density, against an external reference.

Table~\ref{tab:bolza} reports the computation on $S^0_d$ at three
refinement levels. Three things are read from it. The area defect is at
roundoff at every level, so the polygon, its identifications and the
quadrature reproduce $-2\pi\chi = 4\pi$; this is the third rung of
Section~\ref{ssec:gb} measured on the meshes actually used. The computed
$\mu_{0,h}$ is zero to $10^{-13}$, which is
Proposition~\ref{prop:exactfacts}(ii) and requires the constants to lie in
$\mathcal B_d$, hence the even degrees. And the relative error of $\mu_1$
falls at the rates $3.85$, $7.82$ and $11.84$ for $d = 2, 4, 6$ against the
predicted $2d$ of Corollary~\ref{cor:rates}, reaching $4.5\times10^{-12}$
at $d = 6$ on $9214$ degrees of freedom. The computed eigenvalues are above
the reference at every level, as Proposition~\ref{prop:exactfacts}(i)
requires, and the first cluster has multiplicity three, the three computed
values agreeing to $1.4\times10^{-7}$ at $d = 6$, $L = 2$.

\begin{table}[htbp]
\centering
\caption{The Bolza surface with its hyperbolic metric: first nonzero
eigenvalue on $S^0_d(\HH/\Ga,\tri)$ at three refinement levels, against the
high-precision value $\mu_1 = 3.8388872588421995$ of Strohmaier and Uski
\cite{StrohmaierUski13}. The area column is the defect of
$\int_F dA_{\HH}$ against $4\pi = -2\pi\chi$ under the assembly quadrature,
the zero column is the computed $\mu_0$, which is reproduced to roundoff because the
constants lie in $\mathcal B_d$ at even degree, and the rates are measured
against the predicted $2d$ of Corollary~\ref{cor:rates}.}
\label{tab:bolza}
\footnotesize
\begin{tabular}{rrrrllll}
\toprule
$d$ & $L$ & triangles & $\dim S^0_d$ & area defect & $\mu_{0,h}$ & $\mu_{1,h}$ & rel.\ error (rate) \\
\midrule
2 & 1 & 32 & 62 & $1.42\times10^{-14}$ & $4.44\times10^{-16}$ & 4.307173488000 & $1.22\times10^{-1}$ \\
 & 2 & 128 & 254 & $1.78\times10^{-15}$ & $2.66\times10^{-15}$ & 3.873155718099 & $8.93\times10^{-3}$ (3.77) \\
 & 3 & 512 & 1022 & $5.33\times10^{-15}$ & $1.78\times10^{-15}$ & 3.841264437198 & $6.19\times10^{-4}$ (3.85) \\
\midrule
4 & 1 & 32 & 254 & $1.42\times10^{-14}$ & $9.99\times10^{-15}$ & 3.852134233186 & $3.45\times10^{-3}$ \\
 & 2 & 128 & 1022 & $1.78\times10^{-15}$ & $2.66\times10^{-14}$ & 3.838936644476 & $1.29\times10^{-5}$ (8.07) \\
 & 3 & 512 & 4094 & $7.11\times10^{-15}$ & $4.80\times10^{-14}$ & 3.838887477795 & $5.70\times10^{-8}$ (7.82) \\
\midrule
6 & 1 & 32 & 574 & $1.95\times10^{-14}$ & $6.59\times10^{-14}$ & 3.839143822147 & $6.68\times10^{-5}$ \\
 & 2 & 128 & 2302 & $1.78\times10^{-15}$ & $1.09\times10^{-13}$ & 3.838887322669 & $1.66\times10^{-8}$ (11.97) \\
 & 3 & 512 & 9214 & $0$ & $1.38\times10^{-13}$ & 3.838887258860 & $4.54\times10^{-12}$ (11.84) \\
\bottomrule
\end{tabular}
\end{table}

\begin{figure}[htbp]
\centering
\begin{minipage}[t]{0.40\textwidth}\centering\includegraphics[width=\linewidth]{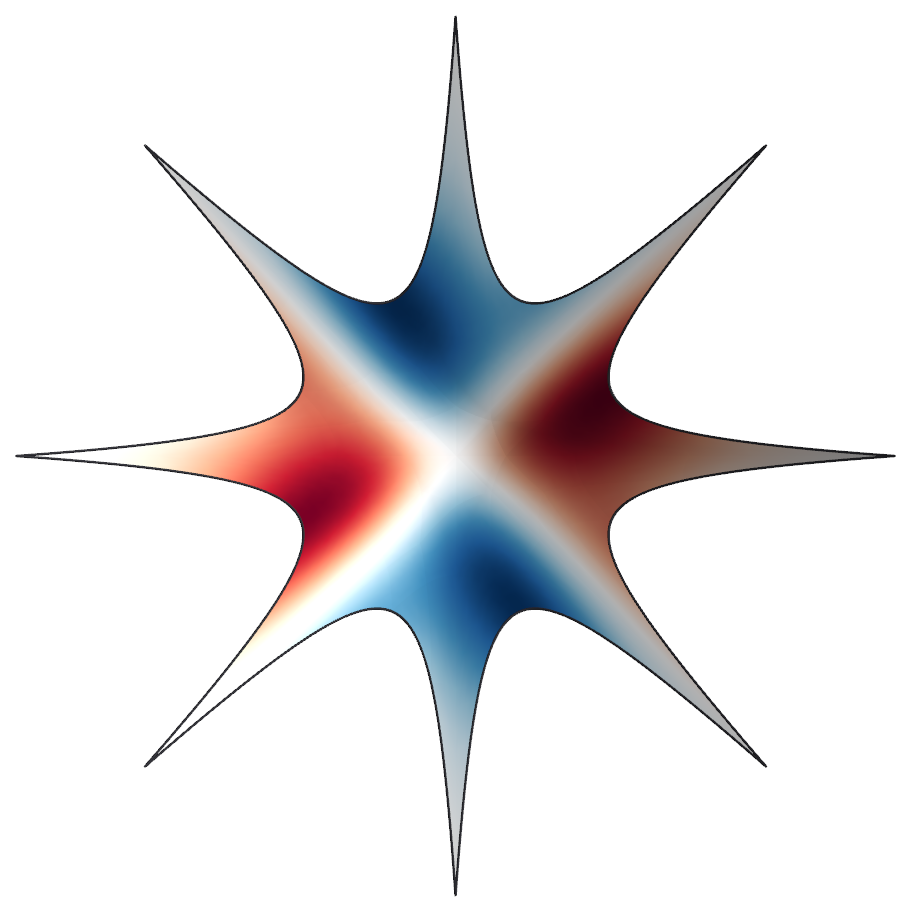}\\[2pt]{\small $\mu_1 = 3.8389$, multiplicity $3$}\end{minipage}\hspace{0.04\textwidth}
\begin{minipage}[t]{0.40\textwidth}\centering\includegraphics[width=\linewidth]{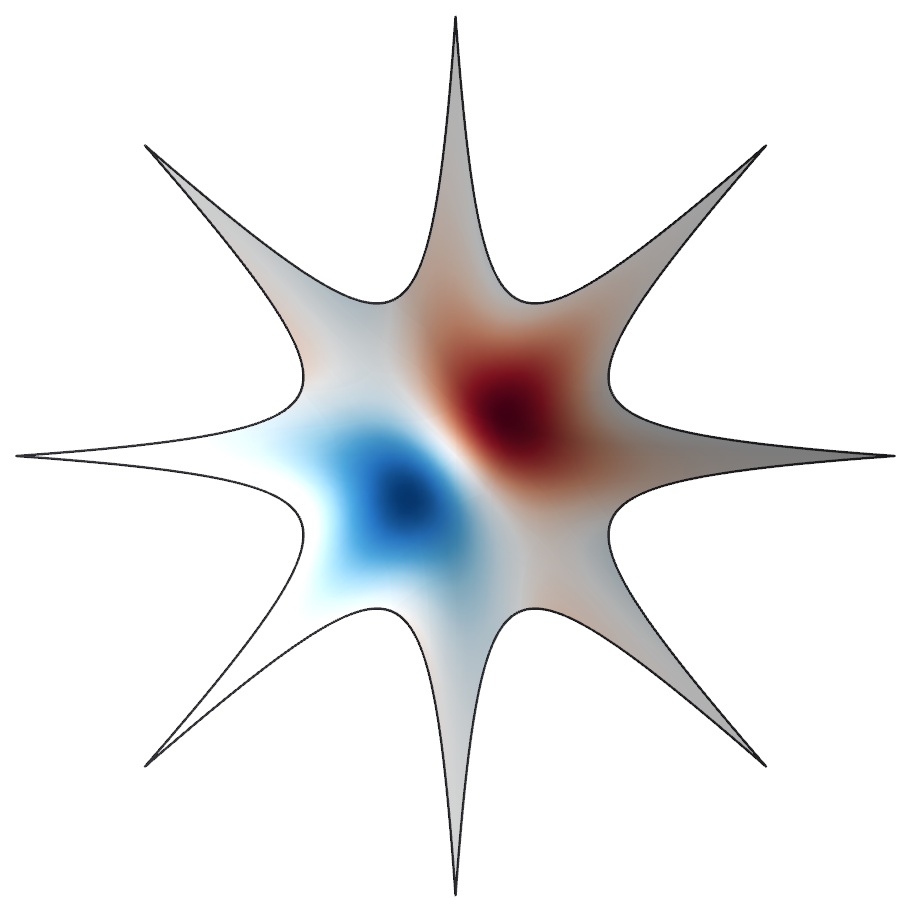}\\[2pt]{\small $\mu_4 = 5.3537$, multiplicity $4$}\end{minipage}
\caption{Eigenfunctions of the Bolza surface drawn on the fundamental
octagon on the hyperboloid, viewed along the $x_0$ axis; one member of
each of the first two eigenspaces. Sign and scale are arbitrary.}
\label{fig:modes}
\end{figure}

The whole spectrum, not only its first value, tests the identifications,
because the multiplicities are forced by the automorphism group of the
surface and are destroyed by a wrong pairing or a corner walk composed in
the wrong order. Table~\ref{tab:bolzaspec} compares the first ten positive
eigenvalues computed at $d = 6$, level $2$, with the high-precision values
of \cite{StrohmaierUski13}. All ten are reproduced, with relative errors
from $1.7\times10^{-8}$ at $\lambda_1$ to $2.9\times10^{-6}$ at $\lambda_{10}$, and
the multiplicities come out as $3, 4, 2, 4, 3, 3, 4, 1, 3, 4$, which are the
values established in \cite{Jenni81, Cook18}; the clusters split by at most
$8\times10^{-5}$, four orders below the gaps between consecutive distinct
eigenvalues, so the multiplicities are unambiguous.
Figure~\ref{fig:modes} shows one eigenfunction from each of the first two
eigenspaces, drawn on the octagon. 

\begin{table}[htbp]
\centering
\caption{The first ten positive eigenvalues of the Bolza surface computed on
$S^0_6(\HH/\Ga,\tri)$ at level $2$ ($2302$ degrees of freedom), against the
high-precision values of Strohmaier and Uski \cite{StrohmaierUski13},
truncated here to twelve digits. The multiplicity column is the number of
computed eigenvalues in the cluster and the spread is its width; the
multiplicities $3,4,2,4,3,3,4,1,3,4$ are those established in
\cite{Jenni81, Cook18} and are forced by the automorphism group of the Bolza
surface, which has order $96$, the largest in genus two. A wrong side
pairing or a corner walk composed in the wrong order changes them.}
\label{tab:bolzaspec}
\footnotesize
\begin{tabular}{rllrll}
\toprule
$j$ & $\lambda_j$ computed & $\lambda_j$ reference & mult. & spread & rel.\ error \\
\midrule
1 & 3.838887344 & 3.838887258842 & 3 & $6\times10^{-8}$ & $2.2\times10^{-8}$ \\
2 & 5.353601449 & 5.353601341189 & 4 & $7\times10^{-8}$ & $2.0\times10^{-8}$ \\
3 & 8.249555650 & 8.249554815201 & 2 & $8\times10^{-7}$ & $1.0\times10^{-7}$ \\
4 & 14.726219099 & 14.726216787789 & 4 & $2\times10^{-6}$ & $1.6\times10^{-7}$ \\
5 & 15.048922049 & 15.048916133267 & 3 & $5\times10^{-6}$ & $3.9\times10^{-7}$ \\
6 & 18.658834379 & 18.658819627260 & 3 & $7\times10^{-6}$ & $7.9\times10^{-7}$ \\
7 & 20.519866153 & 20.519859734142 & 4 & $3\times10^{-7}$ & $3.1\times10^{-7}$ \\
8 & 23.078590433 & 23.078558481382 & 1 & $0$ & $1.4\times10^{-6}$ \\
9 & 28.079666593 & 28.079605737678 & 3 & $6\times10^{-6}$ & $2.2\times10^{-6}$ \\
10 & 30.833132698 & 30.833042737933 & 4 & $8\times10^{-5}$ & $2.9\times10^{-6}$ \\
\bottomrule
\end{tabular}
\end{table}

\subsection{Increasing genus: a ladder from $g = 2$ to $g = 8$}\label{ssec:num-ladder}

Nothing in the construction changes with the genus except the polygon and
its pairings; this experiment tests that claim. The regular $4g$-gon with interior angles
$2\pi/4g$ and opposite sides paired presents a closed orientable surface
of genus $g$ for every $g \ge 2$: the corner walk $j \mapsto j + 2g + 1$
has a single cycle since $\gcd(2g+1, 4g) = 1$, the angle sum is
$4g \cdot 2\pi/4g = 2\pi$, and the area is $4\pi(g-1)$; at $g = 2$ this
is the Bolza octagon. Table~\ref{tab:ladder} runs the same code, with the
polygon as the only input, for $g = 2, \dots, 8$ on $S^0_4$, and reports
the area defect, the computed zero mode and the first eigenvalues. The
computed cluster at the first positive eigenvalue contains three values at
$g = 2$, the Bolza multiplicity, and at least two at every $g \ge 3$, the
second and third computed values agreeing to the digits shown; the full
multiplicities above $g = 2$ were not resolved, since only five eigenvalues
were computed per configuration. The first positive eigenvalue decreases
with $g$, from $3.839$ at $g = 2$ to $0.469$ at $g = 8$,
consistent with the bound $\mu_1 \le 8\pi(g+1)/\operatorname{Area} =
2(g+1)/(g-1)$ of Yang and Yau \cite{YangYau80} and with $\mu_1$ being small
on surfaces with long thin parts. No reference values exist for these
surfaces above $g = 2$; the table stands on its own consistency, the area
defect and the zero mode being the checks, and the values at level $2$ are
the ones to compare against.

\begin{table}[htbp]
\centering
\caption{Genus ladder: the regular $4g$-gon with opposite sides paired,
$g = 2,\dots,8$, on $S^0_4$ at levels $1$ and $2$. For every $g$ the corner
walk $j\mapsto j + 2g + 1 \pmod{4g}$ visits all $4g$ corners in one cycle
($\gcd(2g+1, 4g) = 1$), the angle sum is $2\pi$, and the quotient is a
closed orientable surface of genus $g$ with hyperbolic area $4\pi(g-1)$;
the area column is the defect of the assembly quadrature against that
value. The columns $\mu_1$ and $\mu_3$ give the first and third computed
positive eigenvalues; their agreement at $g \ge 3$ shows a cluster of
multiplicity at least two, and at $g = 2$ the cluster is the Bolza triple.
At $g = 8$ only level $1$ is available; see the text.}
\label{tab:ladder}
\footnotesize
\begin{tabular}{rrrrrllll}
\toprule
$g$ & $n$ & $\chi$ & level & $\dim S^0_4$ & area defect & $\mu_{0,h}$ & $\mu_1$ & $\mu_3$ \\
\midrule
2 & 8 & -2 & 1 & 254 & $8.1\times10^{-13}$ & $0.0\times10^{0}$ & 3.852134 & 3.852532 \\
 &  &  & 2 & 1022 & $3.6\times10^{-15}$ & $1.3\times10^{-14}$ & 3.838937 & 3.838937 \\
3 & 12 & -4 & 1 & 380 & $6.2\times10^{-8}$ & $3.3\times10^{-15}$ & 1.830331 & 1.830331 \\
 &  &  & 2 & 1532 & $5.7\times10^{-12}$ & $3.8\times10^{-15}$ & 1.807001 & 1.807001 \\
4 & 16 & -6 & 1 & 506 & $7.4\times10^{-6}$ & $3.6\times10^{-15}$ & 1.173504 & 1.173504 \\
 &  &  & 2 & 2042 & $5.0\times10^{-10}$ & $1.1\times10^{-15}$ & 1.142510 & 1.142510 \\
5 & 20 & -8 & 1 & 632 & $9.9\times10^{-5}$ & $7.1\times10^{-15}$ & 0.857188 & 0.857188 \\
 &  &  & 2 & 2552 & $8.6\times10^{-9}$ & $2.9\times10^{-15}$ & 0.820911 & 0.820911 \\
6 & 24 & -10 & 1 & 758 & $4.7\times10^{-4}$ & $1.0\times10^{-14}$ & 0.673217 & 0.673217 \\
 &  &  & 2 & 3062 & $6.2\times10^{-8}$ & $1.0\times10^{-14}$ & 0.634085 & 0.634085 \\
7 & 28 & -12 & 1 & 884 & $1.1\times10^{-3}$ & $6.4\times10^{-15}$ & 0.553080 & 0.553080 \\
 &  &  & 2 & 3572 & $2.7\times10^{-7}$ & $1.3\times10^{-15}$ & 0.513179 & 0.513179 \\
8 & 32 & -14 & 1 & 1010 & $1.2\times10^{-3}$ & $1.2\times10^{-14}$ & 0.468515 & 0.468515 \\
\bottomrule
\end{tabular}
\end{table}

The ladder also exposes the limitations of the apparatus, which we state
because they are the practical content of this experiment.

\begin{enumerate}
\item[(i)] \emph{The regular polygon is a poor fundamental domain at large
genus.} Its corner angles are $2\pi/4g$, so the coarse triangles have
angles below $12^\circ$ at $g = 4$ and below $6^\circ$ at $g = 8$, and the
shape-regularity constant in Theorem~\ref{thm:approx} degrades
accordingly. This shows in the area defect at level $1$, which grows from
$10^{-8}$ at $g = 3$ to $10^{-3}$ at $g = 8$, and in the gap between the
level-$1$ and level-$2$ eigenvalues, which grows from $1\%$ at $g = 3$ to
$8\%$ at $g = 7$. The pants decomposition of Section~\ref{ssec:otherdomains} is the remedy,
with all angles $\pi/2$ at every genus; the construction does not depend
on the polygon being regular, and only the mesh layer changes.
\item[(ii)] \emph{The circumradius grows with $g$ and the hyperboloid
coordinates with it.} The corners of the regular $4g$-gon lie at
hyperbolic distance $R$ from the center with $\cosh R = \cot^2(\pi/4g)$,
the regular $n$-gon with interior angle $\alpha$ having $\cosh R =
\cot(\pi/n)\cot(\alpha/2)$ with $n = 4g$ and $\alpha = \pi/2g$; so the
hyperboloid coordinate $x_0 = \cosh R$ is $5.8$ at $g = 2$, $103$ at
$g = 8$, and grows like $16g^2/\pi^2$. The identification of paired boundary
points is done with an absolute tolerance, and at $g = 8$, level $2$, the
roundoff in the transported vertices reaches $10^{-7}$ and the match
fails; the same happens at level $1$ for $g \ge 9$. This is an
implementation limit of the single-polygon presentation, cured by a
relative tolerance or by the pants decomposition, whose pieces each stay
near the origin of their own chart, and it is the reason the table stops
where it does.
\item[(iii)] \emph{The Klein-chart density steepens and the conformal
class is fixed by the polygon.} The corners approach the unit circle as
$g$ grows, so the coarse triangles need a quadrature order that grows with
$g$; and the regular $4g$-gon is one point in a moduli space of dimension
$6g-6$, so the ladder tests the machinery across genus, not the dependence
of the spectrum on the conformal class.
\item[(iv)] \emph{No external reference above genus two.} The Bolza
spectrum is the only published high-precision reference in this family;
above it the checks are internal, the area defect and the zero mode.
\end{enumerate}

\section{Discussion and conclusions}\label{sec:discussion}

Write a closed two-manifold as $X/\Ga$ with a conformal metric
$e^{2\lambda}g_X$, where $X$ is the round sphere with $\Ga$ trivial in
genus zero, the flat plane with $\Ga$ a discrete group of Euclidean motions
when $\chi = 0$, and the hyperbolic plane with $\Ga$ a discrete group of
hyperbolic isometries when $\chi < 0$. Lemma~\ref{lem:transplant} puts the
area in the weight and leaves the Dirichlet energy in the model, so in all
three cases the stiffness matrix is the Dirichlet matrix of the model on the
fundamental domain and the geometry is one scalar at the quadrature points.
The identifications enter as rows of the smoothness matrix and nowhere
else (Proposition~\ref{prop:coeff}), the same rows serving
orientation-preserving and orientation-reversing pairings, and by
Section~\ref{ssec:otherdomains} the polygon itself is inessential: a
triangulation with an isometry per edge is enough. The genus therefore
changes the fundamental domain and its gluing, and neither the spline
spaces nor the assembly.

The numerical analysis is that of a conforming method on a domain represented without approximation in
each of the three geometries. Corollary~\ref{cor:rates} carries no geometric
consistency term, the only variational crime is quadrature, of the mass
form alone on the flat quotients and of both forms on the hyperbolic ones,
and a perturbation of the weight itself acts as a relative error uniform
along the spectrum (Proposition~\ref{prop:exactfacts} and the remark
following it); for a
fixed quotient the conformal factor enters the constants only through
$w_{\min}$, $w_{\max}$ and $\norm{w}_{C^1}$. The experiments bear this out, the same rates
appearing on the torus, the Klein bottle, the M\"obius band and the Bolza
surface. The one model-dependent feature is parity: constants are
representable at every degree in the plane and only at even degree on the
sphere and the hyperboloid. With the locally supported null-space basis of Section~\ref{ssec:smooth},
the reduced operator scales like $h^{-2}$ and the reduced mass matrix is
conditioned uniformly in $h$, with a level-independent stencil
(Section~\ref{ssec:cond}); the constants of that scaling depend on the
scaling of the basis and are not compared here with an unconstrained one.

Three limitations are stated. The uniformizing data, the fundamental domain
with its gluing and the conformal factor, are input; for a surface given
as a mesh they come from a discrete uniformization with its own error. The
conformal class enters through finitely many parameters that sit inside
the gluing rather than in the weight, so a sweep within a class is cheap
and a change of class rebuilds the domain. And a factor with strong
conformal concentration under-resolves on a quasi-uniform mesh; the
experiments use quasi-uniform meshes throughout.

\section*{Code availability}
The programs and data behind every table and figure of this paper, with
instructions for reproducing them, are publicly available at
\url{https://github.com/shelvean/d-pwdg/tree/conformal-bb-splines/conformal_bb_splines}.

\section*{Acknowledgments}
During the preparation of this work the author used Claude Fable 5.1
(Anthropic) for programming support, for checking computations and
derivations, for literature search, and for drafting and editing parts of
the text. The mathematics, the numerical results, the final text, and the
checking of all sources are the author's responsibility.

\end{document}